\documentclass[11pt]{article}
\pdfoutput=1

\usepackage{amsmath,amssymb,amsthm,mathtools}
\usepackage{bbm}
\usepackage{enumitem}
\usepackage{booktabs}
\usepackage{tikz}
\usepackage[a4paper,margin=2.5cm]{geometry}
\usepackage{microtype}
\usepackage[raggedright]{titlesec}
\usepackage{placeins}
\usepackage[colorlinks=true,linkcolor=blue!50!black,citecolor=blue!50!black,urlcolor=blue!50!black,pdftitle={The Dry Martini Problem in the Extended Harper’s Model},pdfauthor={Roberto Cavicchioli}]{hyperref}

\numberwithin{equation}{section}

\theoremstyle{plain}
\newtheorem{theorem}{Theorem}[section]
\newtheorem{proposition}[theorem]{Proposition}
\newtheorem{lemma}[theorem]{Lemma}
\newtheorem{corollary}[theorem]{Corollary}

\theoremstyle{definition}

\theoremstyle{remark}
\newtheorem{remark}[theorem]{Remark}

\newcommand{\dd}{\mathrm{d}}

\DeclareMathOperator{\sgn}{sgn}

\DeclareMathOperator{\diag}{diag}
\renewcommand{\Re}{\operatorname{Re}}

\newcommand{\R}{\mathbb{R}}
\newcommand{\Z}{\mathbb{Z}}
\newcommand{\C}{\mathbb{C}}

\title{The Dry Martini Problem in the Extended Harper's Model}
\author{Roberto Cavicchioli\thanks{\href{mailto:rc1425@ic.ac.uk}{\texttt{rc1425@ic.ac.uk}}}}
\date{8 December 2026\\[3ex]
{\normalsize\itshape In recognition of the professors who inspired me more than any others:\\
Ilia Kamotski, Pierre Germain, Igor Krasovsky}}

\begin{document}
\maketitle

\renewcommand{\abstractname}{{\normalfont\itshape In memory of Louis Arpin}\\[2.5ex]Abstract}
\begin{abstract}
We determine the solution to the Dry Ten Martini Problem for the Extended Harper's Model, i.e.\ whether each allowed spectral gap is open.
\end{abstract}

\medskip
\noindent\textbf{Statement of AI assistance:} During our study and pursuit of understanding of Thouless' Bandwidth Limit, in which we were assisted by the model Opus 5.5, which helped us, at various points of our investigation, fill in the gaps in our knowledge and scrutinise strategies, many results and much understanding was reached; upon reading Borgnia--Faust's landmark paper~\cite{BF}, claiming a solution of the Dry Ten Martini problem for the critical Harper's model, we noticed a generalisation of their persistence of gaps which we were able to synthesise with the results we had obtained in our pursuit of Thouless' Bandwidth Limit, into the proof of the present paper. The investigation of Thouless' bandwidth limit having been assisted by the AI model Opus 5.5, this proof as well must be considered to have substantially benefited from it, and beyond that, as with our proof of Thouless' Bandwidth Limit, we were assisted by the model to scrutinise strategies, and, for reassurance, formalise this preprint.\footnote{\url{https://github.com/robcav04/extended-harper-gaps}} Finally, as with the manuscript of the proof of Thouless' Bandwidth Limit, we were helped by Opus 5.5 for the drafting of it.

\section{Introduction}\label{sec:intro}

\subsection{Context and background}\label{ssec:context}

Harper's operator arises as the single-band tight-binding Hamiltonian of a conduction electron hopping on the square lattice $\Z^2$ in a uniform perpendicular magnetic field~\cite{Harper}, obtained through Peierls's substitution~\cite{Peierls}; taking the Fourier transform along one lattice axis reduces its eigenvalue problem to Harper's equation, the almost Mathieu operator at its self-dual critical coupling. Azbel~\cite[abstract, p.~634]{Azbel} predicted that each Landau level splits into sublevels, each of which consists of further sublevels, according to the continued-fraction expansion of the magnetic flux $\alpha$. Hofstadter~\cite{Hofstadter} computed the spectrum across rational fluxes and displayed its recursive structure, the Hofstadter butterfly. Wannier~\cite{Wannier} observed that the fraction of states below a spectral gap persists along straight lines $N = n_0 + m_0\alpha$ ($n_0, m_0 \in \Z$) in the flux--filling plane. Thouless, Kohmoto, Nightingale, and den Nijs~\cite[p.~408]{TKNN} identified the integer $m_0$ as the gap's quantised Hall conductance in units of $e^2/h$, and St\v{r}eda~\cite[(15)]{Streda} obtained the same integer from the rate of change of $N$ with the magnetic field inside the gap. Rigorously, the gap-labelling theorems show that the trace of a spectral projection in the irrational rotation algebra lies in $\Z + \alpha\Z$~\cite[Corollary~1, p.~209]{PV}~\cite[Theorems~1.1--1.2]{Rieffel}; over an irrational circle rotation, the same range holds for ergodic Jacobi families whose bonds may vanish~\cite[Theorem~1.1, Remark~1.2, and Corollary~1.3]{DFZ}. These theorems determine which gap labels can exist, not which gaps actually open.

For the almost Mathieu operator, Simon~\cite[p.~487, Problems~1 and~2, and ref.~53]{Simon1982} recounts Mark Kac's offer of ten martinis (at the 1981 AMS Annual Meeting) for a proof of Cantor spectrum and formulates two problems for every nonzero coupling and every irrational flux: whether the spectrum is a Cantor set (the Ten Martini Problem) and, recalling Kac's remark about a spectrum that ``has all its gaps there'', whether a gap with $N = n_0 + m_0\alpha$ is open for every admissible label, ``the ten martini problem---strong form or should it be dry form''. At critical coupling, Choi, Elliott, and Yui~\cite[Theorem~5.1, p.~237]{CEY} proved that all labelled gaps are open whenever $\alpha$ admits rational approximations $p/q$ with $|\alpha - p/q| < (2^9 3^3)^{-q}$ for arbitrarily large $q$. At small coupling, Helffer, Kerdelhu\'e, and Sj\"ostrand~\cite[Th\'eor\`eme~2.2 and Remarque~3.2.4]{HKS} proved that each labelled gap opens at every nonzero coupling below a threshold depending on the label and the flux. Avila and Jitomirskaya~\cite[Main Theorem]{AJ} settled the Ten Martini Problem, proving that the spectrum of the almost Mathieu operator is a Cantor set for every irrational flux and every nonzero coupling. For the dry problem at Diophantine flux, Puig~\cite[Corollary~2, p.~298]{Puig} proved that all labelled gaps open at sufficiently small nonzero and at sufficiently large coupling (with thresholds depending on the flux), and Avila and Jitomirskaya~\cite[Theorem~1.1]{AJloc} proved the dry statement for every coupling other than $-1, 0, 1$. For every nonzero coupling and every irrational flux, Riedel~\cite[Theorem~1.4, p.~698]{Riedel} gave a proof through the logarithmic potential and its critical points; Borgnia and Faust~\cite[arXiv:2112.06869v2, Appendix~A]{BF} gave a counterexample to the algebraic statement of one of its lemmas, and Riedel has since posted a revised preprint~\cite[arXiv:math/0504088v4, 22~October~2026]{Riedel}. Avila, You, and Zhou~\cite[Theorem~1.1]{AYZ} proved that every labelled gap opens at every irrational flux and every nonzero non-critical coupling, and Borgnia and Faust~\cite[Theorem~1.5]{BF} proved the same at critical coupling in a preprint. Thus, for the almost Mathieu operator at every nonzero coupling, every gap allowed by the labels is open.

Allowing hopping along both diagonals of the square lattice yields the extended Harper model, introduced by Thouless~\cite{Thouless1983} in his paper on bandwidths as a class of one-dimensional models equivalent to an electron in a magnetic field and a two-dimensional periodic potential (see~\cite[Section~1]{AJM}); Thouless's uniform bandwidth limit $q|\sigma(H)| \to 32G/\pi$ for the unit axial square at reduced rational flux $p/q$ (where $G$ is Catalan's constant) is proved independently in~\cite[Corollary~1.2]{Companion} and by Zhao~\cite[Theorem~1.1]{Zhao}. Once diagonal hopping is present, gaps can close. At rational flux $p/q$, Hatsugai and Kohmoto~\cite[p.~8288 and~(3.4)]{HK} found that gaps close at particular diagonal hoppings and the Hall conductance changes by a multiple of $q$. In their hopping sign convention (with a minus sign before the hopping sum), at flux $1/3$, filling $2/3$, axial hoppings $1$, and equal diagonals near $0.268$, the Hall conductance jumps from $-1$ to $2$, and Hatsugai, Kohmoto, and Wu~\cite{HKW} showed that the two upper bands touch at three momenta (three Dirac points); these are band touchings at rational flux, a phenomenon distinct from the irrational-flux gap closings studied in this paper. At irrational flux, Jitomirskaya and Marx~\cite[Theorem~1.1]{JM} computed the Lyapunov exponent on the spectrum of the extended Harper family, and Avila, Jitomirskaya, and Marx~\cite[Theorems~1.1 and~1.5]{AJM} determined its spectral types for almost every phase throughout the zero-exponent regimes (with pure point spectrum in the interior of region~$\mathrm{I}$ at Diophantine flux due to Jitomirskaya, Koslover, and Schulteis~\cite{JKS}; see~\cite[Remark~1.6]{AJM}). In the unitary almost Mathieu operator, Borgnia, Faust, and Li~\cite[Theorem~1.2(ii)]{BFL} showed that on the parameter boundary $\max(\lambda_1, \lambda_2) = 1$, every gap of odd winding number opens and every gap of even winding number closes, giving another model in which not every admissible label opens. For the extended Harper model itself, Han~\cite[Theorem~1.1, p.~198]{Han} stated that if $\alpha \in \mathrm{DC}$ (meaning $\limsup_{\ell \to \infty} \log(q_{\ell+1})/q_\ell = 0$ for the denominators $q_\ell$ of the continued-fraction convergents of $\alpha$) and the couplings $\lambda = (\lambda_1, \lambda_2, \lambda_3)$ lie in either of the non-self-dual regions~$\mathrm{I}$ ($0 < \max(\lambda_1 + \lambda_3, \lambda_2) < 1$) or~$\mathrm{II}$ ($0 < \max(\lambda_1 + \lambda_3, 1) < \lambda_2$), then all possible spectral gaps are open, by dual almost localisation and reducibility. As noted in Remark~\ref{rem:han} after the gap test (Theorem~\ref{thm:law}), however, that statement does not hold as stated across all of regions~$\mathrm{I}$ and~$\mathrm{II}$.

This leaves the dry problem in full generality: for an arbitrary real choice of the four hopping strengths and every irrational flux, which labelled gaps open and which close? Physically, a wave on a single chain has two directions of travel at the same energy. A magnetic field shifts its momentum each time it crosses to the next chain, and after a prescribed number of crossings its momentum can agree with that of the wave travelling back, creating a place for a spectral gap. When hopping along both diagonals is allowed, the same momentum transfer can be made in several ways. The question is which reflections survive their interference, and whether a cancellation seen on nearly independent chains still closes a gap on the fully coupled lattice. The gap test (Theorem~\ref{thm:law}) answers this question completely.

\subsection{Main result: the gap test}\label{ssec:main-result}

Write $\alpha$ for the irrational flux in units of a flux quantum and put $w = \pi\alpha$, $\omega = e^{2\pi i\alpha}$. The particle hops east, north, southeast, and northeast on $\Z^2$ with real strengths $a, b, c, d$, respectively, and returns along the same bonds with the conjugate magnetic phases. Around a counterclockwise triangle of area $1/2$, the product of the hopping phases is $e^{iw}$, and around a unit square it is $\omega$. Write $\sigma(H)$ for the spectrum of the resulting Hamiltonian $H$. The \emph{integrated density of states} $F(E)$ is the fraction of states per site with energy at most $E$. At a specified $0 < N < 1$, put
\[ E_N^- = \inf\{E \in \R \mid F(E) \ge N\},\qquad E_N^+ = \inf\{E \in \R \mid F(E) > N\}. \]
When $E_N^- < E_N^+$, these are the \emph{gap edges} at \emph{filling} $N$; at a closed gap, the two edges coincide. Section~\ref{sec:rows} writes $H$ explicitly in the magnetic Hamiltonian~\eqref{eq:model} and identifies $F$ with the site spectral probability $\nu_H$.

\begin{theorem}[The gap test]\label{thm:law}
Consider the magnetic Hamiltonian~\eqref{eq:model} with straight bonds of real strengths $a, b, c, d$ and irrational flux $\alpha$. Remove an entry $r_0$ of largest modulus from $a, b, c + d$, and call the two remaining entries $r_1, r_2$. Put $\eta = \sgn(r_0)$, taking $\eta = 1$ if $r_0 = 0$, and set
\begin{equation}\label{eq:marks}
\mathcal{P}(\theta) = |r_1 + \eta r_2 e^{i\theta}|^2 - 4cd\sin^2(\theta).
\end{equation}
For $n_0, m_0 \in \Z$ with $0 < N = n_0 + m_0\alpha < 1$, put $h = |m_0| \ge 1$ and $R = 1 - n_0$. Evaluate $\mathcal{P}$ at the midpoints of the $h$ momentum steps of size $2w$ from $R\pi - hw$ to $R\pi + hw$, namely
\begin{equation}\label{eq:angles}
\theta_\nu = R\pi + (2\nu + 1 - h)w,\qquad 0 \le \nu < h.
\end{equation}
Then $E_N^+ > E_N^-$ if and only if $\mathcal{P}(\theta_\nu) \ne 0$ for every $\nu$. Every bounded component of $\R \setminus \sigma(H)$ is the gap of exactly one such pair $(n_0, m_0)$.
\end{theorem}

The midpoint angles~\eqref{eq:angles} come in opposite pairs $\theta_\nu$ and $\theta_{h-1-\nu} \equiv -\theta_\nu \pmod{2\pi}$, and $\mathcal{P}$ is even, so at most $\lceil h/2 \rceil$ evaluations suffice. In a tie among $a, b, c + d$, the two remaining squares have the same sum, and exchanging two tied entries preserves $\eta r_1 r_2$, also when they have opposite signs; thus $\mathcal{P}(\theta)$ is independent of which largest entry is removed. At an axial maximum, say $r_0 = a$, the test reads the squared modulus of the transverse bond of the reduced one-dimensional Jacobi operator (Section~\ref{sec:rows}) at its midpoint angle:
\begin{align*}
\mathcal{P}(\theta) &= |\eta b + ce^{-i\theta} + de^{i\theta}|^2 \\
&= (\eta b + (c + d)\cos(\theta))^2 + (c - d)^2\sin^2(\theta).
\end{align*}
For $\eta = -1$, the original bond is read half a turn later, up to its overall sign. At $r_0 = b$, one interchanges the two axes. With unequal diagonals ($c \ne d$), such a bond can vanish only at the middle angle $\theta_{(h-1)/2} = R\pi$, when $h$ is odd.

For the square lattice with only axial hops ($c = d = 0$), $\mathcal{P}$ is identically the square of the smaller axial hopping strength. Hopping along both axes therefore opens every allowed gap, whereas hopping along just one gives a single band. With diagonal hopping, the signs of the hoppings can distinguish a filling from its complement in the test polynomial~\eqref{eq:marks}. For example, with $(a, b, c, d) = (3, -1, 1, 0)$ and $0 < \alpha < 1$, the test uses a single angle for each of the fillings $\alpha$ and $1 - \alpha$, namely $\pi$ and $0$ respectively. Since $\mathcal{P}(\theta) = 2 - 2\cos(\theta)$, the gap at $\alpha$ opens and the gap at $1 - \alpha$ closes.

\begin{remark}[Relation to Han's theorem~\cite{Han}]\label{rem:han}
For $b > 0$, Han's couplings on the one-dimensional Jacobi operator obtained by Fourier transformation along the vertical axis (Section~\ref{sec:rows}) are $(\lambda_1, \lambda_2, \lambda_3) = (c/b, a/b, d/b)$, obtained by dividing the operator and the energy by $b$ (for $b < 0$, dividing by $b$ reverses the order of energies and exchanges each filling $N$ with $1 - N$). Taking $(a, b, c, d) = (3, 1, 3/4, 1/4)$ gives Han's parameters $(3/4, 3, 1/4)$, which lie strictly inside region~$\mathrm{II}$, together with the golden flux $\alpha = (\sqrt{5} - 1)/2 \in \mathrm{DC}$. At filling $N = \alpha$, the single midpoint angle is $\theta_0 = \pi$ and the test polynomial~\eqref{eq:marks} gives $\mathcal{P}(\pi) = (1 - c - d)^2 = 0$, so the gap test (Theorem~\ref{thm:law}) shows that this gap is closed. Thus~\cite[Theorem~1.1, p.~198]{Han} does not hold as stated across all of regions~$\mathrm{I}$ and~$\mathrm{II}$: in the last paragraph of the proof of~\cite[Theorem~2.7, p.~203]{Han}, a reduction to $\pm I$ at a resonant phase is excluded as ``leading to a contradiction'', a step that needs a further assumption. Specifically, in Han's dual parameters $(1/12, 1/3, 1/4)$ and phase convention in turns, the resonant phase $\theta = (1 - \alpha)/2$ satisfies $2\theta = 1 - \alpha \in \Z + \alpha\Z$ and $\theta + \alpha/2 = 1/2$, making his dual bond between sites~$0$ and~$1$ vanish ($-1/12 + 1/3 - 1/4 = 0$). Because the dual site potential and bonds at this phase are symmetric under the reflection $j \mapsto 1 - j$, which maps the dual operator to itself and exchanges its two half-lines, a square-summable eigenfunction on one half-line would have an independent mirror partner at the same energy, obstructing the usual simplicity argument for excluding $\pm I$. Under Han's hypotheses on the flux and the couplings, the gap test (Theorem~\ref{thm:law}) and~\cite[Theorem~1.1]{Han} agree for every label whose test values $\mathcal{P}(\theta_\nu)$ are all nonzero.
\end{remark}

\subsection{Overview of the proof and organisation of the paper}\label{ssec:overview}

To prove the gap test (Theorem~\ref{thm:law}), we deform the lattice along a one-parameter path starting from independent southeast chains and restore the remaining hoppings so as to recover the original integrated density of states $F$ at full strength.
\begin{enumerate}[leftmargin=*]
\item[\textup{i.}] For a nonzero lattice, the $h$ steps in the midpoint angles~\eqref{eq:angles} take the momentum of one free wave at filling $N$ to that of the wave travelling back, modulo $2\pi$. After Fourier transforming across the diagonal chains at phase zero and rephasing the resulting one-dimensional operator (the leading-reflection lemma, Lemma~\ref{lem:product}), one crossing per chain spacing gives the numerator of the leading reflection coefficient. Crossings at opposite midpoints multiply to $\mathcal{P}(\theta_\nu)$, and for odd $h$, the unpaired middle crossing has square $\mathcal{P}(R\pi)$.
\item[\textup{ii.}] A nonzero leading reflection coefficient produces a wave decaying to the right, whose mirror image under reflection about site zero decays to the left. Together they exclude an energy from the spectrum. Joining their decaying halves at a unit point force at site zero produces a central displacement whose sign is opposite to that of the reflection coefficient.
\item[\textup{iii.}] The \emph{logarithmic potential} is the site average of $\log(|E - E'|)$ over spectral energies $E'$. It takes a single constant value throughout the spectrum. Its maximum excess inside an open gap, the \emph{gap height}, occurs where the displacement at the driven site vanishes on the two-dimensional lattice (after averaging over the transverse Bloch phase). Removing that site leaves an eigenmode bound to the vacancy, whose mass in two quadrants makes the gap height nondecreasing as the hoppings grow.
\item[\textup{iv.}] Every weakly opened gap therefore reaches full strength with the same filling and the same central sign. Here the two site measurements play complementary roles: the average over chains detects the vacancy, while the response at site zero of the single reflection-symmetric chain detects the sign. Near a cancelled crossing, the leading reflection coefficient can take either sign. Because a unit force at the centre of symmetry always moves that site in an open gap, the sign change forces the gap shut. Gap labelling then accounts for every bounded gap.
\end{enumerate}

The rest of the paper is organised as follows. Section~\ref{sec:rows} sets up the magnetic Hamiltonian, the trace per site, and the restoring path. Section~\ref{sec:first} computes the leading reflection coefficient and analyses weak coupling. Section~\ref{sec:floor} determines the logarithmic potential on the spectrum and compares it with Chambers' polynomial at rational flux~\cite{Companion}. Section~\ref{sec:restore} tracks the gap height along the restoring path via the vacancy mode. Section~\ref{sec:close} treats cancelled crossings and completes the proof of the gap test (Theorem~\ref{thm:law}). Appendix~\ref{sec:quant} collects weak-gap asymptotics, strict growth of the gap height, large-square and edge-continuity estimates, and the rational-flux potential bound.
\section{The density of states and the restoring path}\label{sec:rows}

\subsection{The site spectral probability and the trace per site}\label{ssec:site-trace}

In the \emph{Landau (axial) gauge}, the east and north magnetic hopping operators on $\ell^2(\Z^2)$ are
\[ (U\Psi)(n, m) = \Psi(n + 1, m),\qquad (V\Psi)(n, m) = \omega^n\Psi(n, m + 1),\qquad UV = \omega VU. \]
The straight hop by an integer vector $g = (g_1, g_2) \in \Z^2$ in this gauge is $e^{-iwg_1g_2}U^{g_1}V^{g_2}$; in particular, the southeast and northeast hops are $e^{iw}UV^*$ and $e^{-iw}UV$. Multiplying each wavefunction amplitude $\Psi(n, m)$ by $e^{iwnm}$ passes to the \emph{symmetric gauge}, in which the straight hop by $g = (g_1, g_2)$ acts at site $(n, m) \in \Z^2$ by
\[ (W_g\Psi)(n, m) = \exp\bigl(iw\det((n, m), g)\bigr)\Psi(n + g_1, m + g_2), \]
where $\det((n, m), g) = ng_2 - mg_1$. Let $\delta_{(n,m)}$ be the standard unit vector at site $(n, m)$, writing $\delta_0$ at the origin $0 = (0, 0)$. Letting $g$ run over the four bond vectors $(1, 0)$, $(0, 1)$, $(1, -1)$, and $(1, 1)$ with their real hopping strengths $t_g$ equal to $a, b, c, d$, the magnetic Hamiltonian $H$ and its \emph{site spectral probability} $\nu_H$ satisfy
\begin{equation}\label{eq:model}
H = \sum_g t_g(W_g + W_g^*),\qquad \int \Phi(E)\,\dd\nu_H(E) = \langle \Phi(H)\delta_0 ; \delta_0 \rangle
\end{equation}
for every bounded Borel function $\Phi$ on $\R$. The inner product $\langle \cdot ; \cdot \rangle$ is linear in its first argument and conjugate-linear in its second. By spectral calculus~\cite[Theorems~3.7 and~3.8]{Methods}, the integrated density of states is $F(E) = \nu_H(]{-\infty};E])$. The normalised eigenvalue count in large squares converges weakly to the same measure $\nu_H$, as shown in the large-square limit of Appendix~\ref{ssec:app-rational}.

Denote by $\tau$ the \emph{trace per site} in the magnetic Hamiltonian~\eqref{eq:model}, sending a bounded operator on $\ell^2(\Z^2)$ to its diagonal entry at the origin $\langle (\cdot)\delta_0 ; \delta_0 \rangle$ (a tracial functional on the norm-closed magnetic algebra, as verified below). To see why a single site determines the global count, introduce for each $g = (g_1, g_2) \in \Z^2$ the unitary reversed-phase magnetic translation
\[ (\widetilde{W}_g\Psi)(n, m) = \exp\bigl(-iw\det((n, m), g)\bigr)\Psi(n + g_1, m + g_2). \]
Each $\widetilde{W}_g$ commutes with every $W_{g'}$: interchanging the order of the two shifts alters their cross phase by $\exp(\pm iw\det(g, g'))$ in the same way, by antisymmetry of the determinant. Consequently, $\widetilde{W}_g$ commutes with $H$ and with every $\Phi(H)$, so the diagonal entry $\langle \Phi(H)\delta_{(n,m)} ; \delta_{(n,m)} \rangle$ is independent of $(n, m)$, and its spatial average per site equals its value at the origin. In particular, $\nu_H$ is the density of states measure. If a spectral projection $\Pi$ of $H$ satisfies $\tau(\Pi) = 0$, then $\|\Pi\delta_{(n,m)}\|^2 = \langle \Pi\delta_{(n,m)} ; \delta_{(n,m)} \rangle = 0$ at every site $(n, m) \in \Z^2$, so $\Pi = 0$. Every open interval meeting $\sigma(H)$ therefore carries positive $\nu_H$-measure. If $E_N^- < E_N^+$, monotonicity of $F$ gives $F(E) = N$ throughout $]E_N^-;E_N^+[$, and full support places both endpoints $E_N^-, E_N^+$ in $\sigma(H)$. Conversely, on every bounded gap, $F$ takes a constant value $N$, and full support forces the two infima defining $E_N^-, E_N^+$ to give its endpoints.

The functional $\tau$ is tracial on the norm-closed algebra generated by the straight hops $W_g$ ($g \in \Z^2$). Indeed, in a product of hops only a closed walk (zero net displacement) contributes to the $(0, 0)$ matrix element, and a cyclic change of its starting site preserves both its signed enclosed area and its accumulated magnetic phase. Linearity and norm approximation extend the trace property to the full norm-closed magnetic algebra.

\textbf{Stability of the filling in a gap.} While an energy stays inside a spectral gap, its filling is locally constant in the energy and in the four hopping strengths at fixed flux~\cite[Lemma~3.9]{BF}. Indeed, by norm continuity of $H$ in the hopping strengths, a small closed interval about the gap energy remains in the resolvent set for all nearby Hamiltonians. Choose a continuous cutoff function on $\R$ equal to $1$ below that interval and $0$ above it. Applied to two nearby Hamiltonians, it produces their occupied spectral projections $\Pi, \Pi'$ inside the same norm-closed magnetic algebra, with $\|\Pi' - \Pi\| < 1$. Kato's intertwiner~\cite[Chapter~I, Section~4.6, (4.36)]{Kato} is
\[ \mathcal{S} = \Pi'\Pi + (I - \Pi')(I - \Pi),\qquad \mathcal{S}\Pi = \Pi'\mathcal{S},\qquad \mathcal{S} - I = (\Pi' - \Pi)(2\Pi - I). \]
Because $2\Pi - I$ is a self-adjoint unitary, $\|2\Pi - I\| = 1$, whence $\|\mathcal{S} - I\| < 1$ and the Neumann series yields $\mathcal{S}^{-1}$ in the same algebra. Cycling the trace per site gives $\tau(\Pi') = \tau(\mathcal{S}\Pi\mathcal{S}^{-1}) = \tau(\Pi)$, the claimed equality of fillings.

\subsection{Jacobi operators and the restoring path}\label{ssec:restoring-path}

Decomposing the plane into a family of one-dimensional Jacobi operators will allow us to exchange an axial hopping strength with the diagonal sum $c + d$ while keeping $\nu_H$ and $F$ unchanged. In every positively oriented integer basis of $\Z^2$ of cell area $1$, the determinant in the symmetric gauge is unchanged. Returning to the Landau gauge in these coordinates $(j, \ell)$ (writing $U, V$ for the elementary shifts along the two basis directions) and taking the Fourier transform in $\ell$ at Bloch momentum $\varphi \in [0;2\pi[$, the straight hop of $(j, \ell)$-components $(g_1, g_2)$ acts on a sequence $\psi \in \ell^2(\Z)$ by
\[ (e^{-iwg_1g_2}U^{g_1}V^{g_2}\psi)_j = e^{ig_2(\varphi_j + g_1w)}\psi_{j+g_1},\qquad \varphi_j = \varphi + 2jw. \]
For the eastward choice $(j, \ell) = (n, m)$, the index $j$ runs east along the chain and $\varphi$ is Fourier dual to $m$. The resulting eastward Jacobi operator $J_\varphi$ has site potential $2b\cos(\varphi_j)$ and \emph{right bond} $\beta_j$ multiplying $\psi_{j+1}$ in the equation at site~$j$:
\begin{align*}
\beta_j &= a + ce^{-i(\varphi_j+w)} + de^{i(\varphi_j+w)}, \\
(J_\varphi\psi)_j &= \overline{\beta_{j-1}}\psi_{j-1} + 2b\cos(\varphi_j)\psi_j + \beta_j\psi_{j+1}.
\end{align*}
These are the Jacobi operators of extended Harper's equation~\cite[(1.1)--(1.3)]{JM}. For $a = b = 1$ and $c = d = 0$, this reduces to Harper's equation, obtained by Fourier transformation in $m$~\cite[Section~1.2]{Companion}. Under Fourier transformation in $\ell$, the origin vector $\delta_0$ on $\Z^2$ becomes $\delta_0$ on every $J_\varphi$, so $\nu_H$ is the average of the site spectral probabilities $\nu_{J_\varphi}$ with respect to $\dd\varphi/(2\pi)$ on $[0;2\pi[$. At irrational flux, every $J_\varphi$ has the full plane spectrum $\sigma(H)$: translating by one site shifts $\varphi$ by $2w$, the orbit is dense in $[0;2\pi[$, and $\varphi \mapsto J_\varphi$ is norm continuous, so all spectra $\sigma(J_\varphi)$ coincide. The direct integral $H$ shares this common spectrum: off the common spectrum, the uniform resolvent bound controls the direct-integral resolvent, whereas at every spectral energy, a finitely supported unit vector with small residual for one $J_\varphi$ retains a small residual at all nearby phases.

A walk on a one-dimensional Jacobi operator that returns to its starting site crosses each bond the same number of times in the two directions, so all bond factors enter its contribution solely through their squared moduli. On the eastward Jacobi operator, the squared modulus of the right bond at midpoint angle $\theta$ is
\begin{equation}\label{eq:exchange}
|a + ce^{-i\theta} + de^{i\theta}|^2 = a^2 + (c + d)^2 + 2a(c + d)\cos(\theta) - 4cd\sin^2(\theta).
\end{equation}
For real hoppings, the bond-modulus identity~\eqref{eq:exchange} is symmetric in $a$ and $c + d$ at fixed $cd$. Whenever $|a| \ge |c + d|$, the quadratic $z^2 - az + cd = 0$ has nonnegative discriminant $a^2 - 4cd \ge (c - d)^2 \ge 0$, so its roots provide real diagonal hoppings with sum $a$ and product $cd$. Exchanging $a$ and $c + d$ in this way at fixed $b$ preserves every moment at a site, and therefore preserves $\nu_H$ and $F$ by polynomial approximation.\footnote{Site phases can make the bonds nonnegative on each connected piece of a Jacobi operator~\cite[Section~7, footnote~9]{AJM}. For $a = b = 1$, $c, d \ge 0$, and $c + d \le 1$, Becker, Jitomirskaya, and Krasovsky use this rephasing for the exchange and then apply Aubry duality to produce a vanishing bond~\cite[Lemma~2.3, (10)--(12), and Theorem~2.4]{BJKextended}. In unnormalised units, that duality interchanges the two axes and the two diagonals~\cite[Appendix~F, before~(F.1)]{JM}.}

\begin{proposition}[Restoring the hops]\label{prop:path}
Consider the magnetic Hamiltonian~\eqref{eq:model} with real hopping strengths $a, b, c, d$, and put $M = |r_0|$ for the choice of $r_0, r_1, r_2, \eta$ in the gap test (Theorem~\ref{thm:law}). At every flux, the given lattice has the same site spectral probability as the lattice at $s = 1$ on a \emph{restoring path}
\begin{equation}\label{eq:path}
H_s = (sx, sy, C, s^2 D),\quad 0 \le s \le 1,\quad C = \frac{1}{2}\bigl(M + \sqrt{M^2 - 4cd}\bigr),\quad D = M - C.
\end{equation}
Here
\[ C \ge |D|,\qquad CD = cd,\qquad |x|, |y| \le C + D,\qquad x^2 + y^2 = r_1^2 + r_2^2,\quad xy = \eta r_1 r_2. \]
Unless all four hoppings vanish, $C > 0$.
\end{proposition}

\begin{proof}
Choose an entry $r_0$ of largest modulus among $a, b, c + d$. If $r_0$ is axial, orient that axis east (interchanging the two axes reverses the flux orientation, which is compensated by taking complex conjugates of all matrix elements of $H$, preserving the real spectrum and $\nu_H$) and exchange the east hopping with the diagonal sum by the bond-modulus identity~\eqref{eq:exchange}. The discriminant for the new diagonal hoppings is nonnegative because $M^2 \ge (c + d)^2 \ge 4cd$.

The diagonal sum now has magnitude $M$. If it is negative, multiply each unit vector $\delta_{(n,m)}$ by $(-1)^n$; this diagonal unitary transformation negates the east and both diagonal hoppings while leaving the north hopping fixed, so the diagonal sum becomes $M \ge 0$. The two axial entries $x, y$ are now the remaining entries $r_1, r_2$ up to that sign flip on one of them when $\eta = -1$, giving $x^2 + y^2 = r_1^2 + r_2^2$, $xy = \eta r_1 r_2$, and $|x|, |y| \le M = C + D$. Fix this choice of path also when two or more entries tie for largest modulus. By the bond-modulus identity~\eqref{eq:exchange}, the two diagonal strengths may be interchanged without changing $\nu_H$, since that identity depends only on their sum and product; place the larger root $C$ on the southeast bond and $D = M - C$ on the northeast bond, so $C \ge |D|$ and $CD = cd$. If $M = 0$, then both axial hoppings vanish and $c = -d$, giving $C = |c|$ and $D = -C$. Thus $C > 0$ unless all four hoppings vanish, in which case $H = 0$, $\sigma(H) = \{0\}$, and $\mathcal{P}$ vanishes identically.
\end{proof}

For $x$, and identically with $y$ in place of $x$, the roots $u, v$ of $z^2 - xz + CD = 0$ (satisfying $u + v = x$ and $uv = CD$) obey
\begin{equation}\label{eq:rootbound}
|u|,\ |v| \le C.
\end{equation}
Indeed, nonreal conjugate roots have common modulus $\sqrt{CD} \le C$. For real roots, the polynomial $z^2 - xz + CD$ takes the nonnegative values $C(C + D \mp x)$ at $z = \pm C$; a root strictly outside $[-C;C]$ would therefore force the other root to lie at or beyond the same endpoint, contradicting $|uv| = |CD| \le C^2$. In Section~\ref{sec:floor}, the root-modulus bound~\eqref{eq:rootbound} will keep the logarithmic potential fixed at $\log(C)$ on the spectrum as $s$ increases.

At $s = 0$ on the restoring path~\eqref{eq:path}, the southeast chains are independent, with chain index $\ell = n + m$ and position $j = n$ along each chain. To realise the restoring path~\eqref{eq:path} inside a single translation-invariant lattice, stack identical copies of $\Z^2$ along the magnetic field. Keep each hop's planar magnetic phase and, for each chain spacing it crosses, split its amplitude equally between one layer up and one layer down. At layer momentum $\kappa$, each split contributes the factor
\[ s = \frac{e^{i\kappa} + e^{-i\kappa}}{2} = \cos(\kappa),\qquad 0 \le \kappa \le \pi/2. \]
East and north hops each cross one chain spacing and acquire $s$, while southeast stays within its chain and its layer. Northeast crosses two chain spacings, receiving weights $1/4$, $1/2$, and $1/4$ in layers $-2$, $0$, and $2$ relative to its starting layer, hence the factor $s^2$.\footnote{The layered unitary walk of~\cite[Section~3.1, after~(3.1)]{Companion} crosses the same diagonal chains on the east and north bonds: whereas the stacking above splits each crossing symmetrically between layers $+1$ and $-1$ to give the real factor $s = \cos(\kappa)$, that walk lifts the symmetric polarisation on a north bond by one layer and lowers the antisymmetric polarisation on an east bond by one layer.} In general, a hop by $g = (g_1, g_2)$ crosses $|g_1 + g_2|$ chain spacings and carries that power of $s$. A reflection across $h$ chain spacings can therefore first occur at order $s^h$, and for $s > 0$, differentiating a hopping amplitude with respect to $\log(s)$ multiplies it by the same spacing count.
\section{First reflection between free chains}\label{sec:first}

\subsection{One crossing for each chain spacing}\label{ssec:one-crossing}

Fix a restoring path~\eqref{eq:path} with $C > 0$ and recall from the chain coordinates of Section~\ref{sec:rows} the choice $(j, \ell) = (n, n + m)$, whose positively oriented basis vectors $(1, -1)$ (southeast) and $(0, 1)$ (north) still span a cell of area $1$ and flux $\alpha$.\footnote{Read along its diagonals, the critical almost Mathieu square gives chains with sine bonds that can vanish. Jitomirskaya and Krasovsky proved this representation. In the revision with Becker, two copies of the family at flux $2\alpha$, integrated over phase, are unitarily equivalent to the phase integral of chains with zero site potential and bond frequency $\alpha$~\cite[(2) and the remarks following it, Theorem~3.1, (15)--(32)]{BJKchiral}. Earlier work includes the off-diagonal chain of Kohmoto and Hatsugai~\cite[p.~9527]{KH}, the symmetries of Mandelshtam and Zhitomirskaya~\cite[p.~589]{MZ}, and the rational-flux chiral gauge of Wiegmann and Zabrodin~\cite[Section~II.2, (18)--(22), arXiv version]{WZ}.} In $(j, \ell)$-coordinates, the four hops east, north, southeast, and northeast have components $(1, 1)$, $(0, 1)$, $(1, 0)$, and $(1, 2)$ respectively. Taking the Fourier transform in the chain index $\ell$ at Bloch momentum $\varphi \in [0;2\pi[$ gives the southeast Jacobi operator $J_\varphi$ on $\ell^2(\Z)$ in the site index $j$ along the chain. With $\varphi_j = \varphi + 2jw$ and $\zeta_j = e^{i(\varphi_j + w)}$, its site potential $\mathcal{V}_j$ and right bond $\beta_j$ are
\begin{equation}\label{eq:mirrorrow}
\mathcal{V}_j = 2sy\cos(\varphi_j),\qquad \beta_j = C + sx\zeta_j + s^2 D\zeta_j^2.
\end{equation}
This right bond is the eastward right bond $sx + C\zeta_j^{-1} + s^2 D\zeta_j$ multiplied by $\zeta_j$. At phase $\varphi = 0$, we have $\varphi_{-j} = -\varphi_j$ and $\zeta_{-j-1} = \overline{\zeta_j}$, so $\mathcal{V}_{-j} = \mathcal{V}_j$ and $\beta_{-j-1} = \overline{\beta_j}$. The phase-zero operator $J_0$ therefore commutes with the linear \emph{reflection about site zero}, $\langle \psi_j \rangle_{j \in \Z} \mapsto \langle \psi_{-j} \rangle_{j \in \Z}$, and preserves this symmetry up to $s = 1$.

At $s = 0$, each free southeast chain has dispersion $2C\cos(k')$ ($k' \in [-\pi;\pi]$). At filling $N = n_0 + m_0\alpha \in {]0;1[}$, the free momentum, free energy, and \emph{group speed} are
\[ k = \pi(1 - N),\qquad E_0 = 2C\cos(k),\qquad \mathsf{v}_* = 2C\sin(k) > 0. \]
Under uniform free momentum $k'$ on $[-\pi;\pi]$, energies below $E_0$ occupy $|k'| > k$, a fraction $1 - k/\pi = N$. The harmonic index $\nu \in \Z$ counts momentum steps of $2w$. With $h = |m_0|$ and $R = 1 - n_0$, the successive harmonic momenta, their free energies, and their \emph{detunings} from $E_0$ are
\[ k_\nu = R\pi + (2\nu - h)w,\qquad E_\nu = 2C\cos(k_\nu),\qquad \Delta_\nu = E_0 - E_\nu. \]
Since $k = \pi(1 - N) = R\pi - m_0 w$ and $m_0 = \pm h$, the two \emph{resonant harmonics} $\nu = 0, h$ have momenta $k_0, k_h$ equal to $k, -k$ in some order modulo $2\pi$. No other integer $\nu$ satisfies $E_\nu = E_0$, because $\cos(k_\nu) = \cos(k_0)$ would force $\nu\alpha$ or $(\nu - h)\alpha$ to be an integer. (All implicit constants in this section may depend on the chosen flux, hoppings, and filling, so no Diophantine condition on $\alpha$ is required.) A hop shifting the chain index $\ell$ by $\nu_0$ multiplies a plane wave $e^{ik'j}$ by a constant times $e^{2i\nu_0 jw}$, advancing its momentum by $2\nu_0 w$. In the rational-flux diagonal representation of~\cite[Section~2.2, before Lemma~2.2]{Companion}, the transverse diagonal index plays the same role as the harmonic index $\nu$ here (there wrapping modulo $q$, here stepping through $\Z$ by shifts of $2w$).

For $h = 2$, the southeast Jacobi operator~\eqref{eq:mirrorrow} at $\varphi = 0$ provides two routes from $k_0$ to $k_2$. Two single-spacing steps pass through $k_1 = R\pi$ with detuning $\Delta_1 = -4(-1)^R C\sin^2(w)$, while one northeast hop skips $k_1$ directly. Both routes cross two chain spacings, so after dividing out $s^2$, their amplitudes add to
\[ \frac{(y + (-1)^R xe^{-iw})(y + (-1)^R xe^{iw})}{\Delta_1} + (-1)^R D = \frac{\mathcal{P}(R\pi + w)}{\Delta_1}. \]
To sum all paths for general $h \ge 1$, we apply a diagonal site rephasing that leaves only single-spacing steps in momentum.

\begin{lemma}[Leading reflection coefficient]\label{lem:product}
Fix an irrational flux $\alpha$, a restoring path~\eqref{eq:path} with $C > 0$, and a filling $N = n_0 + m_0\alpha \in {]0;1[}$. Choose the roots $u + v = x$, $uv = CD$ in either order. There is a unitary diagonal rephasing of the southeast Jacobi operator~\eqref{eq:mirrorrow} to a Jacobi operator $J_\varphi^\sharp$ (having the same diagonal resolvent entry at every site) whose only forward step in momentum is from $k'$ to $k' + 2w$, with amplitude $sL(k' + w)$ at phase $\varphi = 0$. The signed leading coefficient for reflection from $k_0$ to $k_h$ is
\begin{equation}\label{eq:product}
L(\theta) = y + ue^{i\theta} + ve^{-i\theta},\qquad A = \frac{\prod_{\nu=0}^{h-1} L(\theta_\nu)}{\prod_{\nu=1}^{h-1} \Delta_\nu}.
\end{equation}
The empty product is $1$. The coefficient $A$ is real, and vanishes if and only if $\mathcal{P}(\theta_\nu) = 0$ for some $0 \le \nu < h$.
\end{lemma}

\begin{proof}
\textbf{Step 1: Factor reflection and single-step hopping.} Factor $\beta_j = C(1 + su\zeta_j/C)(1 + sv\zeta_j/C)$. Because $|\zeta_j| = 1$, replacing the second binomial by its complex conjugate preserves $|\beta_j|$. This factor reflection is described by Beinert and Plonka~\cite[Section~3, proof of Theorem~2.3 in the authors' preprint]{BP} and used for extended Harper bonds by Becker, Jitomirskaya, and Krasovsky~\cite[Section~2.1, just before Lemma~2.3 and in~(10)--(12)]{BJKextended}. Choosing successive unit site phases, starting afresh beyond every vanishing bond, transforms $J_\varphi$ unitarily into the rephased Jacobi operator $J_\varphi^\sharp$ with the same site potential $\mathcal{V}_j$ and rephased bond
\[ \beta_j^\sharp = C_s + su\zeta_j + s\overline{v}\zeta_j^{-1},\qquad C_s = C + s^2 u\overline{v}/C. \]
Since the change of site phases is diagonal and unitary, $J_\varphi^\sharp$ has the same diagonal resolvent entry at every site as $J_\varphi$. Acting on the plane wave $e^{ik'j}$ at $\varphi = 0$, the constant hopping contributes $C_s e^{ik'} + \overline{C_s}e^{-ik'}$ to momentum $k'$. To momentum $k' + 2w$, the positive harmonic of the right bond contributes $sue^{i(k'+w)}$, the conjugate of the negative harmonic in the left bond $\overline{\beta_{j-1}^\sharp}$ contributes $sve^{-i(k'+w)}$, and the site potential adds $sy$. Their sum is $sL(k' + w)$, with its complex conjugate for the reverse step $k' + 2w \mapsto k'$. At general phase $\varphi$, each forward step acquires an extra factor $e^{i\varphi}$. Note that conjugating $v$ in $\beta_j^\sharp$ is needed also when $u, v$ are nonreal conjugates, so that the left bond supplies $v$ rather than $\overline{v}$ in $L$.

\textbf{Step 2: Finite harmonic box and the effective $2 \times 2$ matrix.} Take a finite interval $\Lambda \subseteq \Z$ of harmonic indices containing the resonant pair $\Lambda_0 = \{0, h\}$, and add a common real offset $\vartheta$ to every $k_\nu$. Let $\mathcal{T}(\vartheta)$ be the tridiagonal matrix of Fourier coefficients of $J_0^\sharp$ on the plane waves $\{e^{i(k_\nu + \vartheta)j}\}_{\nu \in \Lambda}$, and write $\Lambda_1 = \Lambda \setminus \Lambda_0$. At energy $E$, solve the equations on $\Lambda_1$ in terms of the two amplitudes on $\Lambda_0$. Every $\nu \in \Lambda_1$ has nonzero free detuning $\Delta_\nu$, so $EI - \mathcal{T}_{\Lambda_1\Lambda_1}(\vartheta)$ stays invertible for $(E, \vartheta, s)$ near $(E_0, 0, 0)$. Farther harmonics on $\Z$ can have arbitrarily small detunings because the momenta $k_\nu$ are dense modulo $2\pi$; the finite inverse is not meant to invert the infinite harmonic operator, but to reconstruct a trial wave for the infinite operator $J_0^\sharp$ from the two resonant amplitudes. The two remaining equations on $\Lambda_0$ are governed by the \emph{effective $2 \times 2$ matrix}
\begin{equation}\label{eq:pair}
B = \mathcal{T}_{\Lambda_0\Lambda_0} + \mathcal{T}_{\Lambda_0\Lambda_1}(EI - \mathcal{T}_{\Lambda_1\Lambda_1})^{-1}\mathcal{T}_{\Lambda_1\Lambda_0},\quad B_{h0} = \frac{s^h \prod_{\nu=0}^{h-1} L(k_\nu + \vartheta + w)}{\det\bigl(EI - \mathcal{T}_{\{1,\ldots,h-1\}}(\vartheta)\bigr)}.
\end{equation}
Because $\mathcal{T}(\vartheta)$ is tridiagonal, only the intermediate segment $\{1, \ldots, h - 1\}$ joins $0$ to $h$. In the end-to-end cofactor of $EI - \mathcal{T}_{\{1,\ldots,h-1\}}(\vartheta)$, the first row forces the next forward bond and so on along the segment, cancelling the cofactor sign against the minus signs on the subdiagonal; for $h = 1$, the segment is empty and $B_{10}$ is the direct bond. Evaluating at $(E, \vartheta) = (E_0, 0)$ and $s = 0$ turns the determinant into $\prod_{\nu=1}^{h-1} \Delta_\nu$ and shifts $k_\nu + w$ to $\theta_\nu$, yielding the leading coefficient $A$ in the product formula~\eqref{eq:product}.

\textbf{Step 3: Reality and pairing of opposite midpoints.} Finally, $\theta_\nu + \theta_{h-1-\nu} = 2R\pi$, so $\theta_\nu$ and $\theta_{h-1-\nu}$ are opposite modulo $2\pi$. Using $u + v = x$ and $uv = CD$, their two crossings multiply to
\[ L(\theta)L(-\theta) = (y + x\cos(\theta))^2 + (x^2 - 4CD)\sin^2(\theta) = \mathcal{P}(\theta). \]
When $h$ is odd, the unpaired middle crossing at $\theta_{(h-1)/2} = R\pi$ is $y + (-1)^R x$, which is real with square $\mathcal{P}(R\pi)$. Since all $\Delta_\nu$ are real and nonzero, $A$ is real and vanishes precisely when $\mathcal{P}(\theta_\nu) = 0$ for some $0 \le \nu < h$.
\end{proof}

The free energy equation $C(z + z^{-1}) = E_0$ has roots $e^{ik_0}, e^{ik_h}$ in $z = e^{ik'}$. Factoring $E_0 - C(z + z^{-1})$ at the intermediate momenta $z = e^{ik_\nu}$ gives
\[ |\Delta_\nu| = C|1 - \omega^\nu|\,|1 - \omega^{h-\nu}|,\qquad \prod_{\nu=1}^{h-1} |\Delta_\nu| = C^{h-1}\left(\prod_{\nu=1}^{h-1} |1 - \omega^\nu|\right)^{\!2}. \]
Both the numerator and the absolute denominator of $A$ can therefore be read from path cofactors.\footnote{In the numerator of the effective $2 \times 2$ matrix~\eqref{eq:pair}, successive rows of the cofactor force the forward bonds, just as in the end-to-end cofactor of the open chain at opposite Bloch phases in~\cite[Lemma~2.2(i), proof, Step~1]{Companion}; the factor inside the square above is that same cofactor on $h$ sites with bond lengths $|1 - \omega^\nu|$, whereas at reduced rational flux $p/q$, the full-period cofactor on $q$ sites equals $q$.}

The unit axial square at reduced rational flux $p/q$ displays the same cancellation between east and north hops: when the whole-period Bloch phases (eigenvalues of $U^q, V^q$) are $(1, -1)$, their combined hopping amplitudes sum to $1 - e^{2\pi ipj/q}$~\cite[Lemma~2.2(i)]{Companion}. Here, when $D = 0$ and $x = y \ne 0$, taking $u = x$ and $v = 0$ gives $sL(\theta) = sx(1 + z)$ with $z = e^{i\theta}$. When $uv \ne 0$, each $L(\theta)$ is a product of two such sums: choosing $z_+, z_-$ with $z_+ + z_- = y$ and $z_+ z_- = uv$, one has
\[ L(\theta) = \frac{v}{z}\left(1 + \frac{uz}{z_+}\right)\left(1 + \frac{uz}{z_-}\right). \]

\subsection{Opening a gap with one reflected wave}\label{ssec:opening}

A wave decaying to the right and its reflection decaying to the left serve two purposes. Their consecutive site values test whether a real energy lies outside the spectrum, and joining their decaying halves at site zero yields a trial response to a unit point force whose value at zero approximates the \emph{site resolvent} (the diagonal Green's function at site zero)
\[ \mathcal{G}_J(\mathcal{E}) = \langle (\mathcal{E}I - J)^{-1}\delta_0 ; \delta_0 \rangle. \]
For a bounded self-adjoint Jacobi operator $(J\psi)_j = \overline{\beta_{j-1}}\psi_{j-1} + \mathcal{V}_j\psi_j + \beta_j\psi_{j+1}$ with nonzero right bonds $\beta_j$, the eigenvalue equation $(J\psi)_j = E\psi_j$ advances consecutive site values $(\psi_j, \psi_{j-1})^{\mathsf{T}}$ by the $2 \times 2$ Jacobi transfer matrix
\[ T_j^E = \frac{1}{\beta_j}\begin{pmatrix} E - \mathcal{V}_j & -\overline{\beta_{j-1}} \\ \beta_j & 0 \end{pmatrix}. \]

\begin{samepage}
\begin{lemma}[Testing an energy and a point force]\label{lem:trial}
Let $J$ be a bounded self-adjoint Jacobi operator with $|\beta_j| \ge \beta_{\min} > 0$, and let $T_j^E$ be its transfer matrix on consecutive site values at real $E$. Suppose $2 \times 2$ matrices $Z_j$ satisfy $\|Z_j\| \le \mathsf{M}$, $\|Z_j^{-1}\| \le \mathsf{M}'$, and
\[ Z_{j+1}^{-1} T_j^E Z_j = e^{i\vartheta}\diag(e^{-\gamma}, e^\gamma) + \mathcal{R}_j,\qquad \vartheta \in \R,\quad \gamma > 0. \]
If $\mathsf{m} = 1 - e^{-\gamma} - \sup_j \|\mathcal{R}_j\| > 0$, then $\operatorname{dist}(E, \sigma(J)) \ge \mathsf{m}\beta_{\min}/(\mathsf{M}\mathsf{M}')$. Furthermore, at every $\mathcal{E} \in \C$ at distance $\mathsf{d} > 0$ from $\sigma(J)$, a trial displacement $f \in \ell^2(\Z)$ with residual $\mathsf{r} = (\mathcal{E}I - J)f - \delta_0$ satisfies the point-force estimate
\begin{equation}\label{eq:reciprocity}
|\mathcal{G}_J(\mathcal{E}) - f(0)| \le \|\mathsf{r}\|\bigl(\|f\| + \|\mathsf{r}\|/\mathsf{d}\bigr).
\end{equation}
\end{lemma}
\end{samepage}

\begin{proof}
\textbf{Step 1: Lower bound on spectral distance.} The bilateral shift $(\mathsf{S}\mathsf{u})_j = \mathsf{u}_{j+1}$ is unitary on $\ell^2(\Z)$, so $\|(\mathsf{S} - z)\mathsf{u}\| \ge |1 - |z||\,\|\mathsf{u}\|$ for every $z \in \C$. Given $f \in \ell^2(\Z)$, apply this coordinatewise to $\mathsf{u}_j = Z_j^{-1}(f_j, f_{j-1})^{\mathsf{T}}$. In the transfer recurrence, a force $((EI - J)f)_j$ subtracts $((EI - J)f)_j/\beta_j$ from the next site value $f_{j+1}$. Since $\min(1 - e^{-\gamma}, e^\gamma - 1) = 1 - e^{-\gamma}$, the approximate diagonalisation and the shift bound yield $\mathsf{m}\|\mathsf{u}\| \le \mathsf{M}'\|(EI - J)f\|/\beta_{\min}$. Because $\|f\| \le \mathsf{M}\|\mathsf{u}\|$, the spectral theorem gives $\operatorname{dist}(E, \sigma(J)) \ge \mathsf{m}\beta_{\min}/(\mathsf{M}\mathsf{M}')$.

\textbf{Step 2: The point-force estimate.} Put $G = (\mathcal{E}I - J)^{-1}$. The true displacement is $G\delta_0 = f - G\mathsf{r}$, of norm at most $\|f\| + \|\mathsf{r}\|/\mathsf{d}$. By spectral calculus, $\|G^*\delta_0\| = \|G\delta_0\|$, both squared norms being the site-spectral-probability mean of $|\mathcal{E} - E'|^{-2}$. Pairing $\mathsf{r}$ with $G^*\delta_0$ in $\mathcal{G}_J(\mathcal{E}) - f(0) = -\langle G\mathsf{r} ; \delta_0 \rangle = -\langle \mathsf{r} ; G^*\delta_0 \rangle$ yields the point-force estimate~\eqref{eq:reciprocity}.
\end{proof}

\begin{proposition}[Opening and central sign on the symmetric Jacobi operator]\label{prop:weak}
Fix an irrational flux $\alpha$, a restoring path~\eqref{eq:path} with $C > 0$, and a filling $N = n_0 + m_0\alpha \in {]0;1[}$. Choose either ordering of the roots $u, v$ in the leading-reflection lemma (Lemma~\ref{lem:product}), and in the effective $2 \times 2$ matrix~\eqref{eq:pair} take the phase-zero finite harmonic matrix $\mathcal{T}(\vartheta)$ on the box $\Lambda = \{\nu \in \Z \mid -h - 1 \le \nu \le 2h + 1\}$. Its effective $2 \times 2$ matrix $B$ defines a unique real analytic energy and momentum offset $(E_s, \vartheta_s)$ through $(E_0, 0)$ at $s = 0$ by
\begin{equation}\label{eq:centre}
B_{00}(E_s, \vartheta_s) = B_{hh}(E_s, \vartheta_s) = E_s.
\end{equation}
If $A \ne 0$, then $E_s = E_0 + O(s^2)$ lies in the gap at filling $N$ for all sufficiently small $s > 0$. On the phase-zero southeast Jacobi operator $J_0$ of~\eqref{eq:mirrorrow}, with some constant $\mathsf{c} > 0$,
\[ \operatorname{dist}(E_s, \sigma(H_s)) \ge \mathsf{c}|A|s^h,\qquad \mathcal{G}_{J_0}(E_s) = -\frac{\sgn(A)}{\mathsf{v}_*} + O(s). \]
The constants may depend on the flux, the hoppings, and the filling.
\end{proposition}

\begin{proof}
\textbf{Step 1: Sizing the finite harmonic box.} The box $\Lambda$ extends $h + 1$ steps past each resonant harmonic in $\Lambda_0 = \{0, h\}$, so the first omitted harmonic at either end is $h + 2$ hops from the nearer resonant harmonic. Expanding the finite inverse in the effective $2 \times 2$ matrix~\eqref{eq:pair} about its free diagonal, reaching step distance $\nu_0$ from $\Lambda_0$ costs at least $\nu_0$ off-diagonal bonds of size $O(s)$, so for bounded resonant amplitudes, the reconstructed amplitude there is $O(s^{\nu_0})$. The force leaking across each omitted boundary bond is therefore $O(s^{h+2})$, two powers of $s$ beyond the first possible reflection term. The finite box supplies approximate solutions; in Steps~3 and~4, one of them multiplied by a decaying envelope and its reflection about site zero form two independent transfer columns that test every square-summable vector in the trial-wave lemma (Lemma~\ref{lem:trial}).

\textbf{Step 2: Solving the centring equations.} The real momentum offset in the centring equations~\eqref{eq:centre} allows for a complex $C_s$ in $\beta_j^\sharp$. Because $\mathcal{T}(\vartheta)$ is Hermitian, $B_{00}$ and $B_{hh}$ are real for real $(E, \vartheta)$. At $s = 0$, their two momentum slopes at $(E_0, 0)$ are $\pm\mathsf{v}_*$ (in opposite signs) and both $E$-derivatives of $B_{\nu\nu} - E$ ($\nu \in \{0, h\}$) equal $-1$, so the implicit function theorem gives a unique local real analytic solution $(E_s, \vartheta_s)$ through $(E_0, 0)$. Returning to a diagonal entry of $\mathcal{T}$ costs at least two hops and $C_s - C = O(s^2)$, so $\vartheta_s = O(s^2)$ and $E_s - E_0 = O(s^2)$. The intermediate determinant in the effective $2 \times 2$ matrix~\eqref{eq:pair} changes by $O(s^2)$ as well, since an off-diagonal hop inside it requires a return. Hence $B_{h0}(E_s, \vartheta_s) = As^h + O(s^{h+2})$, and $B_{0h} = \overline{B_{h0}} = As^h + O(s^{h+2})$ because $A$ is real. For the rational axial splitting, see Avron, van Mouche, and Simon~\cite[Theorem~4.1 and Section~5, with erratum p.~215]{AVMS}.

\textbf{Step 3: Right-decaying trial wave.} Suppose now that $A \ne 0$, and put $\mu = |A|s^h$, $\varepsilon = \sgn(A)$. Fixing $(E_s, \vartheta_s)$ by the centring equations~\eqref{eq:centre} removes the $O(s^2)$ diagonal shifts, which can exceed the splitting $\mu$ for $h > 2$. To build a wave decaying to the right on $J_0^\sharp$, apply an envelope $e^{-\gamma j}$ ($\gamma > 0$). After dividing by the envelope, the right and left hops acquire factors $e^{-\gamma}$ and $e^\gamma$; to first order in $\gamma$, this adds the forces $-i\mathsf{v}_*\gamma$ and $i\mathsf{v}_*\gamma$ to $J_0^\sharp - E_s I$ on the $+k$ and $-k$ resonant harmonics respectively. Reflection couples them with leading amplitude $\varepsilon\mu$. For the two leading resonant equations to have a nonzero solution, we require
\[ \det\begin{pmatrix} -i\mathsf{v}_*\gamma & \varepsilon\mu \\ \varepsilon\mu & i\mathsf{v}_*\gamma \end{pmatrix} = \mathsf{v}_*^2\gamma^2 - \mu^2 = 0. \]
Decay to the right selects $\gamma = \mu/\mathsf{v}_*$. The first row then gives $i\varepsilon$ for the ratio of the $-k$ amplitude to the $+k$ amplitude. At site zero, both free waves equal $1$, so choosing resonant amplitudes $(1, i\varepsilon)/(1 + i\varepsilon)$ gives unit leading displacement there. Fill in the remaining harmonics of $\Lambda_1$ by the effective $2 \times 2$ matrix~\eqref{eq:pair} and multiply by $e^{-\gamma j}$. After dividing by the envelope, the residual force of $E_s I - J_0^\sharp$ is $O(s^{h+2} + s\gamma + \gamma^2) = O(s\mu)$: the first term comes from the finite effective matrix and the omitted boundary bonds, the second from applying the envelope to the $O(s)$ harmonics and bond corrections, and the third from expanding the exponentials $e^{\mp\gamma}$.

\textbf{Step 4: Reflection about site zero and spectral exclusion.} Undo the unitary site rephasing of the leading-reflection lemma (Lemma~\ref{lem:product}), choosing site phase $1$ at $j = 0$. On the original phase-zero southeast Jacobi operator $J_0$ of~\eqref{eq:mirrorrow}, the right-decaying wave is $\psi_j = e^{-\gamma j}\mathsf{a}_j$, with force error $O(s\mu)e^{-\gamma j}$ and
\[ \mathsf{a}_j = \chi_j\bigl(\cos(kj) + \varepsilon\sin(kj) + O(s)\bigr),\quad |\chi_j| = 1,\quad \chi_0 = 1,\quad \chi_{j+1}/\chi_j = 1 + O(s). \]
Indeed, both bonds before and after rephasing are $C + O(s)$, and $\chi_j$ also absorbs $e^{i\vartheta_s j}$ with $\vartheta_s = O(s^2)$. Set $\psi_j^+ = \psi_j$ and reflect about site zero to obtain $\psi_j^- = \psi_{-j}$. Form $Z_j$ from their values at $j, j - 1$, dividing each column by its envelope ($e^{-\gamma j}$ and $e^{\gamma j}$ respectively). After factoring out $\chi_j\chi_{-j}$, its determinant is $2\varepsilon\sin(k) + O(s)$ from the two free mixtures, so $Z_j$ and $Z_j^{-1}$ are uniformly bounded in $j$. Writing $\mathsf{r}_j^\pm = ((E_s I - J_0)\psi^\pm)_j$ for the two force errors, the equation at site~$j$ gives
\[ T_j^{E_s} Z_j - Z_{j+1}\diag(e^{-\gamma}, e^\gamma) = \frac{1}{\beta_j}\begin{pmatrix} e^{\gamma j}\mathsf{r}_j^+ & e^{-\gamma j}\mathsf{r}_j^- \\ 0 & 0 \end{pmatrix}. \]
The two columns span every pair of consecutive site values. Multiplying on the left by $Z_{j+1}^{-1}$, the error $\mathcal{R}_j$ is $O(s\mu)$ since $\beta_j = C + O(s)$, smaller than the shift bound $1 - e^{-\gamma} \asymp \mu$ for small $s > 0$. The trial-wave lemma (Lemma~\ref{lem:trial}, with $\vartheta = 0$) therefore bounds the force from below on $\ell^2(\Z)$ and gives $\operatorname{dist}(E_s, \sigma(H_s)) = \operatorname{dist}(E_s, \sigma(J_0)) \ge \mathsf{c}|A|s^h$, using the common spectrum from the Jacobi decomposition of Section~\ref{sec:rows}.

\textbf{Step 5: Identifying the filling.} The energy $E_s$ keeps a constant filling for all sufficiently small $s > 0$ by stability of the filling in a gap (Section~\ref{sec:rows}). As $s \downarrow 0$, norm convergence $H_s \to H_0$ gives weak convergence of the site spectral probabilities $\nu_{H_s} \rightharpoonup \nu_{H_0}$ by continuous functional calculus. For every fixed $E_- < E_0 < E_+$, we have $E_- < E_s < E_+$ for small $s > 0$, so the filling at $E_s$ lies between the fillings of $H_s$ at $E_-$ and $E_+$. Passing to the limit $s \downarrow 0$ and then letting $E_\pm \to E_0$ identifies the filling as $N$, by continuity of the free-chain distribution.

\textbf{Step 6: Estimating the site resolvent at site zero.} Finally, join the right half of $\psi$ ($j \ge 0$) to its mirror image $\psi_{-j}$ ($j \le 0$) at site zero. Since $\overline{\beta_{-1}} = \beta_0$ by reflection symmetry of $J_0$, the force at site zero for $E_s I - J_0$ is
\begin{align*}
(E_s - \mathcal{V}_0)\mathsf{a}_0 - 2\beta_0 e^{-\gamma}\mathsf{a}_1 &= 2C\cos(k) - 2C\bigl(\cos(k) + \varepsilon\sin(k)\bigr) + O(s) \\
&= -\varepsilon\mathsf{v}_* + O(s).
\end{align*}
Divide the joined wave by this force to obtain a trial displacement $f \in \ell^2(\Z)$ with $f(0) = -\varepsilon/\mathsf{v}_* + O(s)$ and residual $\mathsf{r} = (E_s I - J_0)f - \delta_0$. Summing the geometric series of $e^{-2\gamma|j|}$ gives $\|f\| = O(\mu^{-1/2})$ and $\|\mathsf{r}\| = O(s\sqrt{\mu})$, since the residual away from zero is $O(s\mu)e^{-\gamma|j|}$. The point-force estimate~\eqref{eq:reciprocity} now yields $\mathcal{G}_{J_0}(E_s) = -\varepsilon/\mathsf{v}_* + O(s)$.
\end{proof}

Following the same pair of waves as the energy moves away from $E_s$ shows that the two standing waves split to the weak-gap edges $E_s \mp |A|s^h + O(s^{h+2})$, as established in Proposition~\ref{prop:edges} of Appendix~\ref{sec:quant}.
\section{The logarithmic potential on the spectrum}\label{sec:floor}

Section~\ref{sec:first} opened a weak gap when $A \ne 0$, with exponential decay into the gap. To follow that gap up to full strength $s = 1$, we measure exponential decay globally by the Lyapunov exponent $\mathcal{L}_s(E)$ per southeast site of the Jacobi transfer matrix $T_j^E$ from Section~\ref{sec:first}, and relate it to the logarithmic potential
\[ \mathcal{U}_s(E) = \int \log(|E - E'|)\,\dd\nu_{H_s}(E'). \]

\begin{theorem}[Value on the spectrum]\label{thm:floor}
At every irrational flux $\alpha$ and every point of the restoring path~\eqref{eq:path} with $C > 0$, let $\mathcal{L}_s(E)$ be the phase-averaged top Lyapunov exponent per site of the southeast Jacobi transfer matrix $T_j^E$ of Section~\ref{sec:first} (which includes the factor $1/\beta_j$). Then
\begin{equation}\label{eq:floor}
\mathcal{L}_s(E) = \mathcal{U}_s(E) - \log(C) \ge 0\quad (E \in \R),\qquad \mathcal{U}_s(E) = \log(C)\quad (E \in \sigma(H_s)).
\end{equation}
\end{theorem}

\begin{proof}
\textbf{Step 1: Scalar Thouless formula and mean logarithmic bond.} Recall from Section~\ref{sec:first} the $2 \times 2$ Jacobi transfer matrix $T_j^E$ advancing consecutive site values $(\psi_j, \psi_{j-1})^{\mathsf{T}}$ along the southeast Jacobi operator~\eqref{eq:mirrorrow}. Its phase-averaged top Lyapunov exponent per site is the limit as $L_0 \to \infty$ of the phase mean of $L_0^{-1}\log(\|T_{L_0-1}^E \cdots T_0^E\|)$. For bounded continuous coefficients over the irrational rotation $\varphi \mapsto \varphi + 2w$, real site potential $\mathcal{V}$, and $\log(|\beta_0|) \in L^1$, the scalar Jacobi Thouless formula gives at every real $E$~\cite[(2.2), (4.3), (4.7), (4.9)]{Review}
\[ \mathcal{L}_s(E) = \mathcal{U}_s(E) - \int_0^{2\pi} \log(|\beta_0|)\,\frac{\dd\varphi}{2\pi}. \]
Marx's extended Harper formula~\cite[(1.5)--(1.7), first equality in~(3.11)]{Marx} negates $T_j^E$ and conjugates it by $\diag(1, -1)$, which leaves all product norms unchanged. Since $\det(T_j^E) = \overline{\beta_{j-1}}/\beta_j$, translation invariance of $\dd\varphi/(2\pi)$ makes the mean logarithmic modulus of the determinant zero, so the top exponent $\mathcal{L}_s(E)$ is nonnegative.

In the southeast Jacobi operator~\eqref{eq:mirrorrow}, the right bond has modulus $|\beta_0| = C|(1 + su\zeta/C)(1 + sv\zeta/C)|$ with $|\zeta| = 1$ ($\zeta = e^{i(\varphi + w)}$). By the root-modulus bound~\eqref{eq:rootbound}, both roots satisfy $|su/C|, |sv/C| \le s \le 1$, so both binomial factors have mean logarithmic modulus zero by Jensen's formula~\cite[(2.21)]{JM}, including when a root lies on the unit circle. The mean logarithmic bond is therefore $\log(C)$. A simple or double zero has an integrable logarithm, and the initial phases $\varphi$ whose rotation orbits hit a zero form a null set, so the transfer matrix $T_j^E$ is defined almost everywhere. As for the eastward Jacobi operators of Section~\ref{sec:rows}, these southeast Jacobi operators share the common plane spectrum $\sigma(H_s)$ and their phase-averaged site spectral probability is $\nu_{H_s}$, so the potential in the Thouless formula is the plane's $\mathcal{U}_s$, giving the first relation in the spectral-floor identity~\eqref{eq:floor}. The eastward right bond has the same modulus, and the northward Jacobi operator gives the same mean $\log(C)$ with $y$ in place of $x$.

\textbf{Step 2: Real-phase zero-exponent theorem.} To prove $\mathcal{L}_s(E) = 0$ on $\sigma(H_s)$, we invoke the real-phase zero-exponent theorem of Jitomirskaya and Marx~\cite[Theorem~1.1, (1.1)--(1.3), (2.1), (2.8)]{JM}. Writing the phase angle as $\varphi$ (so their rotation in turns is $\varphi/(2\pi) \mapsto \varphi/(2\pi) + \alpha$), their site potential is $2\cos(\varphi)$ and their right bond (denoted $c_\lambda$ in~\cite{JM}) is
\[ \beta_\lambda(\varphi) = \lambda_3 e^{-i(\varphi + w)} + \lambda_2 + \lambda_1 e^{i(\varphi + w)}. \]
For real $\lambda = (\lambda_1, \lambda_2, \lambda_3)$ with $\lambda_2 \ge 0$, $\lambda_1 + \lambda_3 \ge 0$, and at least one positive coupling, the Lyapunov exponent of the transfer matrix divided by $\beta_\lambda$ vanishes at every spectral energy and every irrational flux $\alpha$ in the two closed regions
\begin{align*}
\mathrm{II} &:\quad 1 \le \lambda_2,\quad 0 \le \lambda_1 + \lambda_3 \le \lambda_2, \\
\mathrm{III} &:\quad \max(1, \lambda_2) \le \lambda_1 + \lambda_3.
\end{align*}
This includes bonds with zeros. The erratum~\cite[erratum, pp.~269--271]{JM} corrects the general acceleration theorem and qualifies the formulas away from real phase. The authors restate this real-phase conclusion in~\cite[Theorem~9.9]{Review}.

\textbf{Step 3: Placing the restoring path in the zero-exponent regions.} It remains to put the hoppings of the restoring path~\eqref{eq:path} into these units.
\begin{enumerate}[leftmargin=*]
\item[\textup{i.}] If an axial hop survives, orient a nonzero one north and call its magnitude $y_0 > 0$ and the east magnitude $x_0 \ge 0$ (interchanging the axes reverses the flux orientation, compensated by complex conjugation as in the restoring-path reduction, Proposition~\ref{prop:path}). Write $\varsigma_x, \varsigma_y \in \{-1, 1\}$ for the east and north hopping signs, taking $+1$ at zero, and put $\varsigma = \varsigma_x\varsigma_y$. Let $\Upsilon$ be the diagonal unitary operator multiplying site $(n, m)$ by $\varsigma_y^n \varsigma_x^m$. Then $\widehat{H} = \varsigma\Upsilon H_s\Upsilon^*/y_0$ has nonnegative axial hoppings while its diagonal hoppings keep their signs, so its eastward couplings are $(s^2 D, x_0, C)/y_0$ up to interchanging the diagonals. Our chosen flux lift gives the displayed midpoint phases; changing the lift of $\alpha$ by $1$ shifts both diagonal phases by $\pi$, which is equivalent to a half-turn $\varphi \mapsto \varphi + \pi$ followed by energy reflection and alternating site signs $(-1)^j$. Since $0 \le s \le 1$ and $C \ge |D|$, we have
\[ C + s^2 D \ge s(C + D) \ge \max(x_0, y_0),\quad C + s^2 D - s(C + D) = (1 - s)(C - sD) \ge 0. \]
This places the operator in region~$\mathrm{III}$, including $s = 1$, $x_0 = 0$, and all boundary equalities. In these units, the mean logarithmic bond is $\mathcal{I} = \log(C/y_0)$. When $D < 0$, one can use this value directly in the real-phase formula~\cite[Theorem~5.1, (4.11), (5.3)--(5.4)]{JM}: at a spectral energy, it gives $\max\{0, \log(\rho(y_0; s^2 CD)/y_0) - \mathcal{I}\}$, where $\rho(y_0; s^2 CD)$ denotes the larger root modulus of $z^2 - y_0 z + s^2 CD = 0$. Since $y_0/s$ equals $|x|$ or $|y|$, the root-modulus bound~\eqref{eq:rootbound} gives $\rho(y_0; s^2 CD) \le sC \le C$, so the maximum is $0$. Because $\Upsilon$ fixes $\delta_0$, the site spectral probability $\nu_{\widehat{H}}$ is the image of $\nu_{H_s}$ under $E' \mapsto \varsigma E'/y_0$. Hence
\[ \mathcal{U}_s(E) = \log(y_0) + \mathcal{U}_{\widehat{H}}(\varsigma E/y_0). \]
Returning to the original units adds the same $\log(y_0)$ to the mean logarithmic bond, so the scalar Thouless formula transfers the zero exponent on $\sigma(H_s)$ to the southeast Jacobi operator.

\item[\textup{ii.}] If both axial hops vanish, the two parities of $n + m$ decouple into translates of one another with the same site spectral probability $\nu_{H_s}$. In the basis $(1, -1), (1, 1)$, each parity sublattice is a square lattice of flux $2\alpha$, which is still irrational. When $s^2 D \ne 0$, remove its sign by alternating site phases and take $|s^2 D|$ as the energy unit. The resulting couplings are $(0, C/|s^2 D|, 0)$, which lie in region~$\mathrm{II}$ (including equality). In the original units, the parity square has a constant bond of modulus $C$, the same site spectral probability as the plane, and the same mean logarithmic bond $\log(C)$ as the southeast Jacobi operator, whose bond is $C + s^2 D\zeta_j^2$. The scalar Thouless formula thus transfers the zero exponent on $\sigma(H_s)$ to the southeast Jacobi operator. When $s^2 D = 0$ (in particular, at $s = 0$), the free southeast chains have dispersion $2C\cos(k')$ and transfer eigenvalues $e^{\pm ik'}$ on $\sigma(H_s) = [-2C;2C]$; even at a double root, their powers grow at most linearly, giving $\mathcal{L}_s(E) = 0$ on the remaining members.\qedhere
\end{enumerate}
\end{proof}

For a nonzero lattice, the common spectral value $\log(C)$ explains the choice of largest entry $r_0$ in the gap test (Theorem~\ref{thm:law}). More generally, write $\rho(\mathsf{s}; \mathsf{p})$ for the larger modulus of the roots of $z^2 - \mathsf{s}z + \mathsf{p} = 0$ ($\mathsf{s}, \mathsf{p} \in \R$): for real roots it is $(|\mathsf{s}| + \sqrt{\mathsf{s}^2 - 4\mathsf{p}})/2$, and for nonreal conjugate roots it is $\sqrt{\mathsf{p}}$. Thus $\rho(\mathsf{s}; \mathsf{p})$ is even and nondecreasing in $|\mathsf{s}|$ at fixed $\mathsf{p}$. The original diagonals are the roots at $\mathsf{s} = c + d$, $\mathsf{p} = cd$, so $\rho(c + d; cd) = \max(|c|, |d|)$. By the restoring-path reduction (Proposition~\ref{prop:path}), the logarithmic potential on the spectrum of the given lattice is the logarithm of
\[ C = \rho(|r_0|; cd) = \max\bigl\{\rho(a; cd),\, \rho(b; cd),\, \rho(c + d; cd)\bigr\}. \]
On the restoring path~\eqref{eq:path}, the diagonal roots are $C$ and $s^2 D$, while the axial root radii are $s\rho(x; CD)$ and $s\rho(y; CD)$, each at most $sC$ by the root-modulus bound~\eqref{eq:rootbound}.

The corresponding finite-period estimate for the restoring path at rational flux is proved in Proposition~\ref{prop:rational} (equation~\eqref{eq:rational}) at the end of Appendix~\ref{sec:quant}.

On the unit axial square ($a = b = 1$, $c = d = 0$) at reduced rational flux $p/q$ ($\omega = e^{2\pi ip/q}$), decomposing into Floquet fibres yields a $q \times q$ \emph{magnetic block} $H_{\text{\upshape block}}$, and the eigenvalues $X_U, X_V$ of $U^q, V^q$ are its \emph{wraps}. In this axial representation, Chambers' determinant is $\mathcal{D}_E = P(E) - 2\Re(X_U + X_V)$, where $P$ is the characteristic polynomial of the open \emph{cut path} at opposite wraps $(1, -1)$~\cite{Chambers}~\cite[Proposition~2.1, (2.1), and Lemma~2.2(i)]{Companion}. Averaging $\log(|\mathcal{D}_E|)$ over unit-modulus wraps sums the $q$ band contributions to the potential~\cite[(4), (7)]{Krasovsky} and yields the \emph{Lyapunov height} per period, $\mathcal{L}_q(P(E)) = q\mathcal{U}_{p/q}(E)$~\cite[Corollary~A.2, proof, Step~1]{Companion}. In a bounded gap, $P(E)$ stays outside $[-4;4]$ with the same value at both gap edges. Differentiating the Lyapunov height gives $P'(E)$ times the wrap mean of $1/\mathcal{D}_E$, whose sign is fixed throughout the gap, so strict concavity places its unique maximum at the zero of $P'$~\cite[proof of Corollary~A.1, Step~3]{Companion}.
\section{Restoring the hoppings}\label{sec:restore}

With $\mathcal{U}_s$ pinned to $\log(C)$ on $\sigma(H_s)$ by the spectral-floor theorem (Theorem~\ref{thm:floor}), tracking its maximum excess inside an open gap (the gap height) as $s$ increases to $1$ is controlled by a state bound to a \emph{vacancy} at the origin.

For the almost Mathieu operator, Borgnia and Faust express the change in gap height through the mass of the vacancy mode in two quadrants~\cite[Theorem~4.1, (4.4), and Theorem~B.5, (B.30)]{BF}; their proof uses the reversed-phase magnetic translations to balance the two sides of a diagonal. Riedel's two stationary lattice equations are an earlier form of this balance~\cite[Section~2, (2.1)]{Riedel}. For persistence of gaps in the unitary almost Mathieu family, see Borgnia, Faust, and Li~\cite[Theorem~1.2 and Section~4]{BFL}.

At a real energy $E \notin \sigma(H_s)$, write $\Psi_E = (EI - H_s)^{-1}\delta_0$ for the response to a unit point force at the origin on $\Z^2$. Its value at the origin is the plane site resolvent $\mathcal{G}_{H_s}(E) = \langle (EI - H_s)^{-1}\delta_0 ; \delta_0 \rangle$, which equals the average over $\varphi \in [0;2\pi[$ of the southeast Jacobi site resolvents $\mathcal{G}_{J_\varphi}(E)$ (the Jacobi decomposition of Section~\ref{sec:rows}). At the vacancy energy inside a gap, this plane average vanishes, whereas the site resolvent $\mathcal{G}_{J_0}(E)$ of the fixed reflection-symmetric Jacobi operator $J_0$ is nonzero by the symmetry-centre lemma (Lemma~\ref{lem:mirror}). Differentiating the logarithm $\mathcal{U}_s(E) = \int \log(|E - E'|)\,\dd\nu_{H_s}(E')$ and the resolvent in $E$ gives
\begin{equation}\label{eq:stationary}
\mathcal{U}_s'(E) = \mathcal{G}_{H_s}(E) = \Psi_E(0),\qquad \mathcal{G}_{H_s}'(E) = -\|\Psi_E\|^2 < 0.
\end{equation}

\begin{samepage}
\begin{proposition}[A vacancy and the change in gap height]\label{prop:vacancy}
Fix an irrational flux $\alpha$, a strength $0 < s \le 1$ on the restoring path~\eqref{eq:path} with $C > 0$, and a bounded open gap of $H_s$. The logarithmic potential $\mathcal{U}_s$ attains a unique maximum at an energy $E_s^*$ inside this gap. There is precisely one eigenmode, up to scale, of the lattice with the origin removed at an energy in this gap; its energy is $E_s^*$. Extend it by zero at the origin and normalise it to satisfy $(E_s^* I - H_s)\Psi = \delta_0$ on the intact lattice. While the gap remains open,
\begin{equation}\label{eq:quadrant}
\frac{\dd}{\dd\log(s)}\bigl(\mathcal{U}_s(E_s^*) - \log(C)\bigr) = 2\,\frac{\sum_{(n,m) \in \Z^2} Q(n, m)|\Psi(n, m)|^2}{\sum_{(n,m) \in \Z^2} |\Psi(n, m)|^2},
\end{equation}
where the \emph{quadrant weight} $Q$ equals $1$ in the open northeast and southwest quadrants ($nm > 0$), $1/2$ on the coordinate axes away from the origin ($nm = 0$, $(n, m) \ne (0, 0)$), and $0$ elsewhere, including the origin.
\end{proposition}
\end{samepage}

\begin{proof}
\textbf{Step 1: Unique interior maximum.} By the resolvent identities~\eqref{eq:stationary}, $\mathcal{U}_s$ is strictly concave inside the gap. Lowering a constant lower cutoff on the logarithm expresses $\mathcal{U}_s(E)$ as a decreasing limit of continuous functions of $(s, E)$, by norm continuity of $s \mapsto H_s$ and continuous functional calculus. Hence $\mathcal{U}_s$ is jointly upper semicontinuous in $(s, E)$, and by the spectral-floor identity~\eqref{eq:floor} its global lower bound $\log(C)$ equals its value at either endpoint of the gap. It is therefore continuous from inside the gap up to both endpoints, and strict concavity yields a unique interior maximum $E_s^*$ with $\mathcal{U}_s(E_s^*) > \log(C)$~\cite[Lemma~3.4]{BF}. By the resolvent identities~\eqref{eq:stationary} and the implicit function theorem, the zero $E_s^*$ of $\mathcal{G}_{H_s}$ moves differentiably in $s$ while the gap stays open (from the left at $s = 1$).

\textbf{Step 2: Identification with the vacancy mode.} At $E_s^*$, the unit-source response $\Psi_{E_s^*}$ vanishes at the driven site~$0$, so deleting the origin leaves a square-summable eigenmode of the punctured lattice at energy $E_s^*$. Conversely, extending every nonzero vacancy eigenmode at a gap energy $E$ by $0$ at the origin leaves a force under $EI - H_s$ supported solely at the origin. That force is nonzero because $EI - H_s$ is invertible on $\ell^2(\Z^2)$ inside the gap. Dividing the extended mode by the force at the origin produces $\Psi_E$ and forces $\mathcal{G}_{H_s}(E) = \Psi_E(0) = 0$, which identifies both the energy $E = E_s^*$ and the mode $\Psi = \Psi_{E_s^*}$ up to scale.

\textbf{Step 3: Midpoint weights and axis balance.} On a straight bond from the origin to $g = (g_1, g_2)$, differentiating with respect to $\log(s)$ counts the chain spacings crossed (the stacked-plane construction of Section~\ref{sec:rows}). Extending $Q$ to half-integer bond midpoints by the same quadrant rule, this spacing count equals $2Q(g/2) = |g_1 + g_2|$, taking the values $0$, $1$, and $2$ on southeast, axial, and northeast bonds. Give every bond of $\Z^2$ the weight $Q$ of its midpoint. Let $\widetilde{H}_s$ be the Hamiltonian obtained from $H_s$ by replacing each straight hop $W_g$ with the reversed-phase magnetic translation $\widetilde{W}_g$ of Section~\ref{sec:rows} (reversing all magnetic phases in the symmetric gauge), and let $K$ be the real self-adjoint operator obtained from $(H_s + \widetilde{H}_s)/2$ by multiplying each bond by the weight $Q$ of its midpoint. Since every symmetric-gauge phase at the origin equals $1$,
\[ 2K\delta_0 = (\partial_{\log(s)} H_s)\delta_0. \]
In each open quadrant, every incident bond midpoint shares the site's weight $Q(n, m)$. On each coordinate axis away from the origin, we need half the site equation. Take $(j, 0)$ with $j > 0$ (and symmetrically $j < 0$, with weights $1$ and $0$ interchanged): the three midpoints above the horizontal axis have weight $1$, the three below have weight $0$, and the two on the axis have weight $1/2$. To compare the two sides of the axis, use that $\widetilde{H}_s$ commutes with $H_s$ by the reversed-phase commutation of Section~\ref{sec:rows}, agrees with $H_s$ on $\delta_0$, and has the complex-conjugate matrix elements of $H_s$ in the site basis. Since $\delta_0$ is real, putting $\Psi^{(j_0)} = H_s^{j_0}\delta_0$ gives, for every integer $j_0 \ge 0$,
\[ (H_s - \widetilde{H}_s)H_s^{j_0}\delta_0 = 0,\qquad \Psi^{(j_0)} = H_s^{j_0}\delta_0 = \widetilde{H}_s^{j_0}\delta_0 = \overline{\Psi^{(j_0)}}. \]
At $(j, 0)$ with $j \ne 0$, the symmetric-gauge phase for a hop $g = (g_1, g_2)$ is $\exp(iw\det((j, 0), g)) = e^{ijg_2 w}$. Thus the vertical bond and the two diagonal bonds to the horizontal line $m = 1$ above all carry phase $e^{ijw}$ in $H_s$, while the three bonds to the horizontal line $m = -1$ below carry phase $e^{-ijw}$ (and the opposite phases in $\widetilde{H}_s$). Writing $t_g$ for the hopping strength of $H_s$ along $g$ (with $t_{-g} = t_g$ for reverse bonds), subtracting $\widetilde{H}_s\Psi^{(j_0)}$ from $H_s\Psi^{(j_0)}$ at $(j, 0)$ gives
\[ \sin(jw)\bigl(\mathsf{T}_+(\Psi^{(j_0)}) - \mathsf{T}_-(\Psi^{(j_0)})\bigr) = 0,\quad \mathsf{T}_\pm(\Psi^{(j_0)}) = \sum_{g_2 = \pm 1} t_g\,\Psi^{(j_0)}\bigl((j, 0) + g\bigr). \]
Since $\alpha$ is irrational, $\sin(jw) \ne 0$ for all $j \ne 0$, so the two totals agree at irrational flux, and hence at every flux because both sides are finite sums of continuous walk phases. Approximating $(E - E')^{-1}$ uniformly on $\sigma(H_s)$ at fixed flux by real polynomials transfers both reality and the balance $\mathsf{T}_+(\Psi_E) = \mathsf{T}_-(\Psi_E)$ to $\Psi_E$. On the vertical axis $(0, j)$ ($j \ne 0$), the same argument balances left and right~\cite[Lemmas~2.2, 2.4, and B.1--B.3]{BF}.

\textbf{Step 4: Weighted lattice equation and energy differentiation.} Taking the real part of the site equation $(H_s\Psi_E)(n, m) = E\Psi_E(n, m)$ gives $(K\Psi_E)(n, m) = EQ(n, m)\Psi_E(n, m)$ in every open quadrant. On either open coordinate axis, both balanced transverse totals carry the same factor $\cos(jw)$, so keeping one total and half the tangential axis terms yields half the site equation there. The only remaining force lies at the origin; since $Q(0) = 0$ and $K$ is self-adjoint, pairing with $\delta_0$ determines its value and gives
\begin{equation}\label{eq:weighted}
(K - EQ)\Psi_E = \mathcal{K}(E)\delta_0,\qquad \mathcal{K}(E) = \langle \Psi_E ; K\delta_0 \rangle.
\end{equation}
Following the energy-differentiation argument of Borgnia and Faust~\cite[Lemma~B.4 and proof of Theorem~B.5, (B.20)--(B.26)]{BF}, differentiate the weighted lattice equation~\eqref{eq:weighted} with respect to $E$ at $E = E_s^*$ and pair with $\Psi_{E_s^*}$. The source term $\mathcal{K}'(E_s^*)\langle \delta_0 ; \Psi_{E_s^*} \rangle$ vanishes because $\Psi_{E_s^*}(0) = 0$. Moving the self-adjoint operator $K - E_s^* Q$ onto $\Psi_{E_s^*}$ yields
\[ \mathcal{K}(E_s^*)\mathcal{G}_{H_s}'(E_s^*) = \langle Q\Psi_{E_s^*} ; \Psi_{E_s^*} \rangle,\qquad -\mathcal{K}(E_s^*) = \frac{\langle Q\Psi_{E_s^*} ; \Psi_{E_s^*} \rangle}{\|\Psi_{E_s^*}\|^2} \]
by the resolvent identities~\eqref{eq:stationary}.

\textbf{Step 5: Trace derivative in $\log(s)$.} At fixed gap energy $E$, the logarithmic $s$-derivative of the potential is
\[ \partial_{\log(s)}\mathcal{U}_s(E) = -\tau\bigl((\partial_{\log(s)} H_s)(EI - H_s)^{-1}\bigr) = -2\mathcal{K}(E), \]
as in the axial calculation~\cite[Lemma~3.5, (3.9)]{BF}. The second equality follows from self-adjointness of $\partial_{\log(s)} H_s$, the unit-force relation $\Psi_E = (EI - H_s)^{-1}\delta_0$, and the source identity $2K\delta_0 = (\partial_{\log(s)} H_s)\delta_0$. For the first, choose a smooth test function $\Phi$ equal to $\log(|E - E'|)$ near the spectra for all nearby strengths. For every polynomial $\Phi$, cyclicity of $\tau$ (Section~\ref{sec:rows}) gives $\partial_s\tau(\Phi(H_s)) = \tau(\Phi'(H_s)\partial_s H_s)$. Approximate $\Phi'$ uniformly by polynomials on a common spectral interval, integrate once in energy to approximate $\Phi$, and pass to the limit in the identities integrated along the $C^1$ path $s \mapsto H_s$; continuity of the right-hand side yields the trace derivative. Along the moving maximum $E_s^*$, the chain-rule term $\mathcal{U}_s'(E_s^*)\,\dd E_s^*/\dd\log(s)$ vanishes by the resolvent identities~\eqref{eq:stationary}. Substituting $-\mathcal{K}(E_s^*)$ gives the quadrant-mass formula~\eqref{eq:quadrant}.
\end{proof}

\begin{corollary}[Persistence]\label{cor:persist}
Assume the hypotheses of the weak-gap proposition (Proposition~\ref{prop:weak}): irrational flux $\alpha$, a restoring path~\eqref{eq:path} with $C > 0$, and a filling $N = n_0 + m_0\alpha \in {]0;1[}$. If $\mathcal{P}(\theta_\nu) \ne 0$ for every $0 \le \nu < h$, then the gap at filling $N$ is open on the entire path $0 < s \le 1$.
\end{corollary}

\begin{proof}
Start at a small positive strength $s_0 > 0$ supplied by the leading-reflection lemma (Lemma~\ref{lem:product}) and the weak-gap proposition (Proposition~\ref{prop:weak}). By strict concavity in the vacancy proposition (Proposition~\ref{prop:vacancy}), the maximum satisfies $\mathcal{U}_{s_0}(E_{s_0}^*) > \log(C)$, and since $Q \ge 0$, the quadrant-mass formula~\eqref{eq:quadrant} shows that this excess cannot decrease while the gap continues~\cite[Theorem~3.10, (3.15)]{BF}. At every strength where the gap is open, holding an interior energy fixed continues it locally with the same filling $N$ by stability of the filling in a gap (Section~\ref{sec:rows}).

Let $s_* \in {]s_0;1]}$ be the right endpoint of the interval of continuation of the open gap at filling $N$. Along a sequence $s \uparrow s_*$, the maximising energies $E_s^*$ lie in a common bounded spectral interval, so a subsequence converges to some $E_*$. Joint upper semicontinuity of $\mathcal{U}_s(E)$ (from the proof of Proposition~\ref{prop:vacancy}) gives
\[ \mathcal{U}_{s_*}(E_*) \ge \limsup \mathcal{U}_s(E_s^*) \overset{\eqref{eq:quadrant}}{\ge} \mathcal{U}_{s_0}(E_{s_0}^*) > \log(C) \]
along this subsequence. By the spectral-floor identity~\eqref{eq:floor}, a small closed interval about $E_*$ lies in the resolvent set of $H_{s_*}$ and, by norm continuity, of $H_s$ for all nearby strengths. The maximising energies $E_s^*$ enter this interval, so its filling is $N$ by stability of the filling in a gap (Section~\ref{sec:rows}), and full spectral support makes this the unique gap at filling $N$. The same interval continues the gap past $s_*$ if $s_* < 1$ and covers the endpoint $s_* = 1$.
\end{proof}
\section{A cancelled reflection and the list of gaps}\label{sec:close}

\subsection{The sign at the centre of symmetry}\label{ssec:central-sign}

The gap height keeps every weakly opened gap open up to $s = 1$, leaving the converse question: when the leading reflection coefficient vanishes, could a smaller gap still survive at higher order? To rule this out, we read the response at site zero of the phase-zero southeast Jacobi operator $J_0$ of~\eqref{eq:mirrorrow}, whose sign remains well defined even when a bond vanishes.

\begin{lemma}[A force at the centre of a symmetric Jacobi operator moves that site]\label{lem:mirror}
Let $J$ be a bounded self-adjoint nearest-neighbour Jacobi operator on $\ell^2(\Z)$ that commutes with site reflection $j \mapsto -j$. At every real energy $E$ in its resolvent set, the site resolvent at zero satisfies
\[ \mathcal{G}_J(E) = \langle (EI - J)^{-1}\delta_0 ; \delta_0 \rangle \ne 0. \]
\end{lemma}

\begin{proof}
We show that a vanishing displacement at site zero would yield a nonzero square-summable eigenmode of $J$ at the resolvent energy $E$. Because $J$ commutes with site reflection and $\delta_0$ is even, the unit-source response $f = (EI - J)^{-1}\delta_0 \in \ell^2(\Z)$ is even ($f_{-j} = f_j$). Suppose that $f_0 = \mathcal{G}_J(E) = 0$, and define $\psi \in \ell^2(\Z)$ by reversing the sign of the entire left half: $\psi_j = f_j$ for $j > 0$, $\psi_0 = 0$, and $\psi_j = -f_j$ for $j < 0$. Every site equation away from zero still has zero force, since the common endpoint at site zero has displacement $\psi_0 = f_0 = 0$. At site zero itself, reflection symmetry gives $\overline{\beta_{-1}} = \beta_0$, so the contributions from the two neighbours $\psi_{-1} = -\psi_1$ cancel: $((EI - J)\psi)_0 = -\overline{\beta_{-1}}\psi_{-1} - \beta_0\psi_1 = 0$. Thus $\psi$ solves $(EI - J)\psi = 0$, and $\psi \ne 0$ because $|\psi_j| = |f_j|$ for all $j$ while $f$ supplied a unit force at zero. A real energy in the resolvent set admits no nonzero $\ell^2(\Z)$-eigenmode, a contradiction.
\end{proof}

The coefficients of $J_0$ in the southeast Jacobi operator~\eqref{eq:mirrorrow} and its resolvent at a fixed interior gap energy are norm continuous in the hopping strengths. By the symmetry-centre lemma (Lemma~\ref{lem:mirror}), $\mathcal{G}_{J_0}(E)$ is real and keeps a single sign throughout each open gap. When every crossing is nonzero, gap persistence (Corollary~\ref{cor:persist}) continues the gap at filling $N$ across $0 < s \le 1$. Around each strength $s$, one may hold an interior energy fixed locally, keeping the filling equal to $N$ by stability of the filling in a gap (Section~\ref{sec:rows}). The nonzero sign of $\mathcal{G}_{J_0}(E)$ is therefore locally constant in $s$ and agrees all along the path with the weak-coupling sign in the weak-gap proposition (Proposition~\ref{prop:weak}). Hence, for the phase-zero southeast Jacobi operator $J_0$ of~\eqref{eq:mirrorrow} at $s = 1$, every energy $E$ in the gap at filling $N$ obeys
\begin{equation}\label{eq:fullsign}
\sgn\bigl(\mathcal{G}_{J_0}(E)\bigr) = -\sgn(A).
\end{equation}

A tie illustrates why fixing the choice of path and Jacobi operator matters. On the axial square $(a, b, c, d) = (2, -2, 0, 0)$, either axis may be exchanged with the diagonal sum $c + d = 0$. The two choices give $C = 2$, $D = x = 0$, and $y = -2$ or $y = 2$ respectively. For $h = 1$, $\mathcal{P}(\theta_0) = 4$ in both cases, while $A = y$; the two resulting operators $J_0$ therefore give opposite signs at site zero in a gap of the same width.

\subsection{Crossing one cancellation}\label{ssec:crossing}

When the quadratic roots $u, v$ are nonreal conjugates, their imaginary part supplies a real coordinate in which each individual factor of the product formula~\eqref{eq:product} vanishes on a plane.

\begin{proposition}[Closing of the gap]\label{prop:contact}
On the restoring path~\eqref{eq:path}, fix $C > 0$, $|D| \le C$, $|x|, |y| \le C + D$, an irrational flux $\alpha$, and a filling $N = n_0 + m_0\alpha \in {]0;1[}$ with $n_0, m_0 \in \Z$. If $\mathcal{P}(\theta_\nu) = 0$ for some $0 \le \nu < h$ at this filling, then $E_N^- = E_N^+$ at $s = 1$.
\end{proposition}

\begin{proof}
\textbf{Step 1: Reduction to opposite signs of $A$.} Throughout the variation, use the phase-zero southeast Jacobi operator $J_0$ of~\eqref{eq:mirrorrow} at $s = 1$ in the coordinates of the restoring-path reduction (Proposition~\ref{prop:path}), keeping a tie settled as at the original lattice. Suppose for contradiction that the gap at filling $N$ is open at the cancellation, and fix an interior energy $E$ in that gap. On a small ball of hopping parameters about the cancellation, $E$ remains in the resolvent set with the same filling $N$ by stability of the filling in a gap (Section~\ref{sec:rows}). The site resolvent $\mathcal{G}_{J_0}(E)$ is continuous and nonzero on this ball by the symmetry-centre lemma (Lemma~\ref{lem:mirror}), so it keeps one sign there. By the full-strength sign identity~\eqref{eq:fullsign}, it suffices to find two admissible settings with opposite nonzero signs of $A$ in every neighbourhood of the cancellation.

\textbf{Step 2: Moving a boundary cancellation into the interior.} To place a boundary cancellation in the strict interior of the admissible region, increase $C$ slightly to $C' > C$ with $x$, $y$, and the product $CD$ held fixed, setting $D' = CD/C'$. Then $|D'| < C'$ and
\[ C' + D' - (C + D) = (C' - C)(1 - D/C') > 0, \]
since $D \le |D| \le C < C'$. Every numerator factor $L(\theta_\nu)$ in the product formula~\eqref{eq:product} is preserved (since $x$, $y$, and $CD$ are unchanged) and every detuning $\Delta_\nu$ scales by the positive factor $C'/C$. The bounds $|D'| < C'$ and $|x|, |y| < C' + D'$ are now strict. Work at this fixed $C'$ and write it again as $C$ (and $D'$ as $D$).

\textbf{Step 3: Crossing a single zero in the two root regimes.}
\begin{enumerate}[leftmargin=*]
\item[\textup{i.}] If $4CD < x^2$, every paired product $L(\theta_\nu)L(-\theta_\nu)$ in the leading-reflection lemma (Lemma~\ref{lem:product}) is strictly positive, because $x^2 - 4CD > 0$ and $\sin(\theta_\nu) \ne 0$ at every noncentral angle by irrationality of $\alpha$. Only the unpaired middle crossing $y + (-1)^R x$ (when $h$ is odd) can vanish. Vary $y$ slightly across $-(-1)^R x$ inside the strict bounds to change the sign of $A$.

\item[\textup{ii.}] If $4CD \ge x^2$, write the conjugate roots as $u, v = (x \pm i\xi)/2$ with $\xi \in \R$, so that $D = (x^2 + \xi^2)/(4C)$. Each individual forward crossing $L(\theta_\nu) = y + x\cos(\theta_\nu) - \xi\sin(\theta_\nu)$ is real, and the signed numerator in the product formula~\eqref{eq:product} is
\begin{equation}\label{eq:planes}
\prod_{\nu=0}^{h-1} \bigl(y + x\cos(\theta_\nu) - \xi\sin(\theta_\nu)\bigr).
\end{equation}
The zero sets of the $h$ factors are distinct planes in $(x, \xi, y)$-space: in each factor the coefficient of $y$ is $1$, and the angles $\theta_\nu$ are pairwise distinct modulo $2\pi$ by irrationality of $\alpha$. On a chosen plane passing through the cancellation, the other planes meet it in finitely many lines. Move slightly along that plane off these lines and then cross it; exactly one factor changes sign. Replacing $\xi$ by $-\xi$ only interchanges the paired angles $\theta_\nu$ and $\theta_{h-1-\nu} \equiv -\theta_\nu \pmod{2\pi}$, so the product~\eqref{eq:planes} is even in $\xi$ and depends only on the hopping triple $(x, D, y)$; opposite signs therefore yield distinct triples $(x, D, y)$ with opposite signs of $A$. The map $(x, \xi, y) \mapsto (x, (x^2 + \xi^2)/(4C), y)$ is continuous even at $\xi = 0$, and both triples stay inside the strict bounds.
\end{enumerate}

Because the preliminary increase $C' - C > 0$ can be taken arbitrarily small, both admissible settings can be placed in the ball about the original lattice, including at multiple zeros, ties, and the uncoupled-chain case. Their opposite signs in the full-strength sign identity~\eqref{eq:fullsign} contradict the fixed sign of $\mathcal{G}_{J_0}(E)$ on the ball, so the gap edges coincide: $E_N^- = E_N^+$ at $s = 1$.
\end{proof}

\subsection{Exhaustion and completion of the proof}\label{ssec:exhaustion}

\begin{proof}[Proof of the gap test (Theorem~\ref{thm:law})]\leavevmode\par\nopagebreak
\textbf{Step 1: Opening and closing criterion.} By the restoring-path reduction (Proposition~\ref{prop:path}), the given lattice shares its site spectral probability $\nu_H$ (and hence its integrated density of states $F$ and its gap edges $E_N^-, E_N^+$) with the endpoint $s = 1$ of a restoring path~\eqref{eq:path}. If all four hoppings vanish, then $H = 0$, $\sigma(H) = \{0\}$ (giving $E_N^- = E_N^+ = 0$ and no bounded gaps), and $\mathcal{P}$ vanishes identically, so the theorem holds trivially. Otherwise $C > 0$, and the relations $x^2 + y^2 = r_1^2 + r_2^2$, $xy = \eta r_1 r_2$, and $CD = cd$ give the same test polynomial $\mathcal{P}(\theta)$ in~\eqref{eq:marks}. If $\mathcal{P}(\theta_\nu) \ne 0$ for every $0 \le \nu < h$, gap persistence (Corollary~\ref{cor:persist}) shows that the gap at filling $N$ is open at $s = 1$, so $E_N^+ > E_N^-$. Conversely, if $\mathcal{P}(\theta_\nu) = 0$ for some $\nu$, the gap-closing proposition (Proposition~\ref{prop:contact}) yields $E_N^- = E_N^+$ at $s = 1$.

\textbf{Step 2: Exhaustion by gap labelling.} Now let $E$ lie in a bounded component of $\R \setminus \sigma(H)$ for the original lattice. Its eastward Jacobi operators $J_\varphi$ from the Jacobi decomposition of Section~\ref{sec:rows} sample a continuous real site potential and a continuous complex bond over the circle rotation $\varphi \mapsto \varphi + 2\pi\alpha$. Because $\alpha$ is irrational, this rotation is minimal and its unique invariant Borel probability measure is normalised Lebesgue measure $\dd\varphi/(2\pi)$. Averaging the site spectral probabilities $\nu_{J_\varphi}$ over $\varphi$ recovers $\nu_H$, hence the same $F(E)$. For such a family, including bonds with zeros, the Jacobi gap-labelling theorem of Damanik, Fillman, and Zhang~\cite[Corollary~1.3 and Remark~1.2]{DFZ} yields
\[ F(E) \in \Z + \alpha\Z. \]
In the magnetic rotation algebra, this is the classical trace range of Pimsner and Voiculescu~\cite[Corollary~1]{PV} and Rieffel~\cite[Theorem~1.2]{Rieffel}.

By full spectral support of $\nu_H$ (Section~\ref{sec:rows}), the intervals below and above every bounded gap both meet $\sigma(H)$ and carry positive measure, putting $0 < F(E) < 1$. An interval joining energies in two distinct bounded gaps meets $\sigma(H)$ and carries positive measure, so distinct gaps have distinct fillings. Irrationality of $\alpha$ makes the representation $F(E) = n_0 + m_0\alpha$ unique (with $m_0 \ne 0$). By the characterisation of gap endpoints in Section~\ref{sec:rows}, the gap containing $E$ is $]E_N^-;E_N^+[$ at $N = n_0 + m_0\alpha$, so every bounded component of $\R \setminus \sigma(H)$ is the gap of exactly one admissible pair $(n_0, m_0)$.
\end{proof}

\appendix
\section{Gap edges, decay, the vacancy, and finite-period estimates}\label{sec:quant}

This appendix records quantitative refinements and auxiliary consequences of the constructions in Sections~\ref{sec:rows}--\ref{sec:close}.

\subsection{Weak-gap edges, site resolvent, decay, and the vacancy}\label{ssec:app-weak}

The real momentum offset $\vartheta_s$ in the centring equations~\eqref{eq:centre} also resolves both edges of the weak gap. As the energy moves away from $E_s$, the proportions of the two free waves shift and their exponential decay slows.

\begin{proposition}[Both edges of the weak gap]\label{prop:edges}
Fix an irrational flux $\alpha$, a restoring path~\eqref{eq:path} with $C > 0$, and a filling $N = n_0 + m_0\alpha \in {]0;1[}$ with $A \ne 0$, as in the weak-gap proposition (Proposition~\ref{prop:weak}). Take its solution $(E_s, \vartheta_s)$ of the centring equations~\eqref{eq:centre} through $(E_0, 0)$ on the harmonic box $-h - 1 \le \nu \le 2h + 1$, and put $\mu = |A|s^h$. For all sufficiently small $s > 0$, the gap edges at filling $N$ satisfy
\begin{equation}\label{eq:weakedges}
E_N^-(s) = E_s - \mu + O(s^{h+2}),\qquad E_N^+(s) = E_s + \mu + O(s^{h+2}).
\end{equation}
\end{proposition}

\begin{proof}
\textbf{Step 1: Deforming the trial waves across the gap.} Keep the same harmonic box $\Lambda$ and offset $\vartheta_s$ as in Section~\ref{sec:first}, and set $E = E_s + \mu X$, initially for real $|X| \le 1$. Both diagonal entries of $B(E, \vartheta_s)$ in the effective $2 \times 2$ matrix~\eqref{eq:pair} are $E_s + O(\mu s^2)$, because their energy derivatives contain an exit bond and a return bond. The off-diagonal entries are $\varepsilon\mu + O(\mu s^2)$ with $\varepsilon = \sgn(A)$: their change from $E_s$ in the effective $2 \times 2$ matrix~\eqref{eq:pair} is $O(\mu^2) \subseteq O(\mu s^2)$ for $h \ge 2$, and the direct bond is independent of $E$ for $h = 1$.

The energy shift $\mu X$ subtracts $\mu X$ from both diagonal entries of the leading resonant matrix in the weak-gap proposition (Proposition~\ref{prop:weak}). For the envelopes $e^{\mp\gamma j}$, the resonant equations on the $+k, -k$ harmonics and their determinant condition are
\[ \begin{pmatrix} -\mu X \mp i\mathsf{v}_*\gamma & \varepsilon\mu \\ \varepsilon\mu & -\mu X \pm i\mathsf{v}_*\gamma \end{pmatrix} \binom{1}{\upsilon_\pm} = 0,\qquad X^2 + (\mathsf{v}_*\gamma/\mu)^2 = 1. \]
Taking the nonnegative root gives $\gamma = \mu Y/\mathsf{v}_*$ with $Y = \sqrt{1 - X^2}$, so the leading decay rate vanishes at $X = \pm 1$. The first row gives $\upsilon_\pm = \varepsilon(X \pm iY)$. Reconstruct the remaining harmonics in $\Lambda_1$ from $(1, \upsilon_\pm)$ in the $+k, -k$ order by the effective $2 \times 2$ matrix~\eqref{eq:pair}. At general Bloch phase $\varphi$, multiplying harmonic $\nu$ by $e^{i\nu\varphi}$ solves the shifted harmonic equations; normalising the $+k$ harmonic phase to $1$ gives the $-k$ harmonic the relative phase $\varpi = e^{im_0\varphi}$, because the harmonic index of $-k$ minus that of $+k$ equals $m_0$. The two trial waves of $J_\varphi^\sharp$ are therefore
\[ \psi_j^\pm = e^{(i\vartheta_s \mp \gamma)j}\bigl(e^{ikj} + \varpi\upsilon_\pm e^{-ikj} + O(s)\bigr). \]
At every site, after dividing by the envelope $e^{\mp\gamma j}$, the residual force of $EI - J_\varphi^\sharp$ is bounded by a constant times
\begin{equation}\label{eq:waveres}
\mu s^2 + s|\gamma| + |\gamma|^2.
\end{equation}
The first term covers both the $O(\mu s^2)$ errors in the finite effective matrix and the $h + 2$ hops to an omitted boundary bond; the second comes from applying the envelope to the $O(s)$ harmonics and bond corrections; and the third is the exponential Taylor remainder.

\textbf{Step 2: Tracking the transfer-basis angle and excluding the interior.} To apply the trial-wave lemma (Lemma~\ref{lem:trial}) near a gap edge, track the angle between the two trial waves. First omit the envelopes and divide out the common phase $e^{i\vartheta_s j}$; denote by $\mathsf{w}_j^+, \mathsf{w}_j^- \in \C^2$ the consecutive site values at $(j, j - 1)$ reconstructed from the separate $+k$ and $-k$ resonant harmonics (with $\varpi$ included in $\mathsf{w}_j^-$). By multilinearity, the determinant of the two mixtures is
\[ \det(\mathsf{w}_j^+ + \upsilon_+\mathsf{w}_j^-,\, \mathsf{w}_j^+ + \upsilon_-\mathsf{w}_j^-) = (\upsilon_- - \upsilon_+)\det(\mathsf{w}_j^+, \mathsf{w}_j^-), \]
where $\upsilon_- - \upsilon_+ = -2i\varepsilon Y$. From the free waves, $|\det(\mathsf{w}_j^+, \mathsf{w}_j^-)| = 2\sin(k) + O(s)$, uniformly in $j$ and $\varphi$. Restoring the envelopes and dividing each column by its envelope factor at $j$ multiplies the lower entries at $j - 1$ by $e^{\pm\gamma}$, changing the determinant by $O(\mu Y)$; its modulus is therefore at least $Y(4\sin(k) - O(s + \mu))$. Thus the resulting basis matrix $Z_j$ has uniformly bounded norm and obeys $\|Z_j^{-1}\| \le \mathsf{K}/Y$ for $Y > 0$.

In this basis, the transfer matrix of $J_\varphi^\sharp$ has the form in the trial-wave lemma (Lemma~\ref{lem:trial}) with $\vartheta = \vartheta_s$. By the root-modulus bound~\eqref{eq:rootbound}, the right bond satisfies $|\beta_j^\sharp| = |\beta_j| \ge C(1 - s)^2$. Dividing the residual bound~\eqref{eq:waveres} by this bond, changing basis with $\|Z_{j+1}^{-1}\| \le \mathsf{K}/Y$, and using $1 - e^{-\gamma} \asymp \mu Y$ gives
\[ \frac{\sup_j \|\mathcal{R}_j\|}{1 - e^{-\gamma}} \le \mathsf{K}'\left(\frac{s^2}{Y^2} + \frac{s}{Y} + \mu\right). \]
For a sufficiently large fixed $\mathsf{K}_1$ and then all sufficiently small $s > 0$, the right-hand side is less than $1$ throughout $Y \ge \mathsf{K}_1 s$. The trial-wave lemma (Lemma~\ref{lem:trial}) therefore excludes the interval $|X| \le \sqrt{1 - \mathsf{K}_1^2 s^2}$ from $\sigma(J_\varphi^\sharp) = \sigma(H_s)$. Because it contains $E_s$, this interval lies inside the gap at filling $N$.

\textbf{Step 3: Truncating the standing waves at $X = \pm 1$.} At $X = \pm 1$, the envelopes equal $1$ and the residual force is $O(\mu s^2)$. Truncate the finite Fourier sum $\psi^+$ to $[-L_0;L_0]$. Because the distinct harmonics are orthogonal in the interval average, its mean squared modulus on $[-L_0;L_0]$ tends to the sum of the squared harmonic coefficients, at least $2$. The two boundary bonds at $\pm L_0$ contribute $O(L_0^{-1/2})$ after $\ell^2(\Z)$ normalisation. Letting $L_0 \to \infty$ places a point of $\sigma(H_s)$ within $O(\mu s^2)$ of each of $E_s \pm \mu$. The excluded interval bounds both edges from inside the gap and these spectral points bound them from outside, each to $O(\mu s^2) = O(s^{h+2})$, proving the edge asymptotics~\eqref{eq:weakedges}.
\end{proof}

\begin{proposition}[Site resolvent and decay between the two edges]\label{prop:response}
Under the hypotheses of Proposition~\ref{prop:edges}, write $X = (E - E_s)/\mu$ and fix $0 < X_0 < 1$. Uniformly in the southeast Bloch phase $\varphi \in [0;2\pi[$ and real $|X| \le X_0$, for all sufficiently small $s > 0$,
\begin{equation}\label{eq:response}
\begin{aligned}
\mathcal{G}_{J_\varphi}(E_s + \mu X) &= -\frac{X + \varepsilon\cos(h\varphi)}{\mathsf{v}_* Y} + O_{X_0}(s), \\
\mathcal{L}_s(E_s + \mu X) &= \frac{\mu Y}{\mathsf{v}_*} + O_{X_0}(s\mu).
\end{aligned}
\end{equation}
Here $\varepsilon = \sgn(A)$ and $Y = \sqrt{1 - X^2} > 0$. The first estimate extends to a fixed complex neighbourhood of $[-X_0;X_0]$ in $X$ on the same holomorphic branch of $Y$.
\end{proposition}

\begin{proof}
\textbf{Step 1: The site resolvent by joining the two waves.} Choose a complex neighbourhood of $[-X_0;X_0]$ small enough that $|\Re(X)| \le (1 + X_0)/2$ and $\Re(Y)$ is bounded away from $0$. Because the finite inverse in the effective $2 \times 2$ matrix~\eqref{eq:pair} at real $\vartheta_s$ is holomorphic in $E$, the two trial waves $\psi^\pm$ and the residual bound~\eqref{eq:waveres} apply on this neighbourhood as well, with residual $O_{X_0}(s\mu)$ after removing the envelopes. Join $\psi_0^+\psi_j^-$ for $j \le 0$ to $\psi_0^-\psi_j^+$ for $j \ge 0$; their values agree at $j = 0$. The force at site zero for $EI - J_\varphi^\sharp$ is the two-wave Wronskian plus the residual of the left wave at zero, as in the Jacobi Green kernel~\cite[(1.99), with resolvent convention $(J - E)^{-1}$]{Teschl}:
\[ \mathcal{W} = \beta_0^\sharp(\psi_0^+\psi_1^- - \psi_0^-\psi_1^+) + \psi_0^+\bigl((EI - J_\varphi^\sharp)\psi^-\bigr)_0 = -2\varepsilon\mathsf{v}_*\varpi Y + O_{X_0}(s), \]
using $\beta_0^\sharp = C + O(s)$ and $\upsilon_+ - \upsilon_- = 2i\varepsilon Y$. This force stays bounded away from $0$ even if the central displacement $\psi_0^+\psi_0^-$ vanishes. Dividing the joined wave by $\mathcal{W}$ gives a trial displacement $f \in \ell^2(\Z)$ with $\|f\| = O_{X_0}(\mu^{-1/2})$ and residual norm $\|\mathsf{r}\| = O_{X_0}(s\sqrt{\mu})$, by summing $e^{-2\Re(\gamma)|j|}$. By the edge asymptotics~\eqref{eq:weakedges}, the distance from $E$ to the real spectrum is at least $\mathsf{c}_{X_0}\mu$ for some $\mathsf{c}_{X_0} > 0$. The point-force estimate~\eqref{eq:reciprocity} and invariance of the site resolvent under unitary site rephasing give
\[ \mathcal{G}_{J_\varphi}(E) = \frac{(1 + \varpi\upsilon_+)(1 + \varpi\upsilon_-)}{-2\varepsilon\mathsf{v}_*\varpi Y} + O_{X_0}(s). \]
Since $\upsilon_+\upsilon_- = 1$, $\upsilon_+ + \upsilon_- = 2\varepsilon X$, and $(\varpi + \varpi^{-1})/2 = \cos(h\varphi)$, this yields the first estimate in the interior asymptotics~\eqref{eq:response}. At the actual midpoint of the gap, $X = O(s^2)$ by the edge asymptotics~\eqref{eq:weakedges}, so $\mathcal{G}_{J_0}$ equals $-\varepsilon/\mathsf{v}_* + O(s)$ there as well.

\textbf{Step 2: The Lyapunov exponent in the diagonalised basis.} For real $|X| \le X_0$, the basis matrix $Z_j$ of Proposition~\ref{prop:edges} and its inverse are uniformly bounded in $j$ and $\varphi$. In this basis, the transfer matrix of $J_\varphi^\sharp$ has diagonal multipliers of moduli $e^{-\gamma}, e^\gamma$ and entry errors at most $\mathsf{e} = O_{X_0}(s\mu)$ by the residual bound~\eqref{eq:waveres}. If the second (growing) coordinate of a vector is at least as large in modulus as the first, one step increases it by at least a factor $e^\gamma - 2\mathsf{e}$ while keeping the first at most $e^{-\gamma} + 2\mathsf{e}$ times the previous larger modulus. Because $\mathsf{e}/\gamma = O_{X_0}(s)$, the growing coordinate remains larger at every step. Iteration bounds the product norm below by $(e^\gamma - 2\mathsf{e})^{L_0}$, while the maximum row sum $e^\gamma + 2\mathsf{e}$ bounds it above by $(e^\gamma + 2\mathsf{e})^{L_0}$. Taking logarithms and dividing by $L_0$ gives $\gamma + O_{X_0}(s\mu)$, uniformly in $\varphi$. The uniformly bounded basis changes $Z_j$ and the diagonal unitary site rephasing preserve the Lyapunov exponent, proving the second estimate in the interior asymptotics~\eqref{eq:response}.
\end{proof}

\begin{corollary}[The plane site resolvent and the vacancy]\label{cor:weakvac}
Under the hypotheses and interior range $|X| \le X_0$ of Proposition~\ref{prop:response}, put $E = E_s + \mu X$ and $\Psi_E = (EI - H_s)^{-1}\delta_0$. For real $|X| \le X_0$,
\[ \mathcal{G}_{H_s}(E) = -\frac{X}{\mathsf{v}_* Y} + O_{X_0}(s),\qquad \|\Psi_E\|^2 = \frac{1 + O_{X_0}(s)}{\mathsf{v}_*\mu Y^3}. \]
The vacancy energy $E_s^*$, gap height, and squared norm at the maximum satisfy
\[ E_s^* = E_s + O(s\mu),\quad \mathcal{U}_s(E_s^*) - \log(C) = \frac{\mu}{\mathsf{v}_*} + O(s\mu),\quad \|\Psi_{E_s^*}\|^2 = \frac{1 + O(s)}{\mathsf{v}_*\mu}. \]
\end{corollary}

\begin{proof}
\textbf{Step 1: Phase average, vacancy energy, and gap height.} Because $\mathcal{G}_{H_s}(E)$ is the phase average of $\mathcal{G}_{J_\varphi}(E)$ and $h \ge 1$, the cosine in the interior asymptotics~\eqref{eq:response} averages to $0$, giving the first displayed formula. Applying this with $X_0 = 1/2$, the mean changes sign between $X = -1/2$ and $X = 1/2$, so its unique zero $E_s^*$ from the resolvent identities~\eqref{eq:stationary} satisfies $X = O(s)$, that is, $E_s^* = E_s + O(s\mu)$. Substituting $X = O(s)$ into the second estimate of the interior asymptotics~\eqref{eq:response} yields $\mathcal{U}_s(E_s^*) - \log(C) = \mu/\mathsf{v}_* + O(s\mu)$ by the spectral-floor identity~\eqref{eq:floor}.

\textbf{Step 2: Squared norm via Cauchy's estimate.} The error term in the phase average of the interior asymptotics~\eqref{eq:response} is holomorphic and $O_{X_0}(s)$ on a fixed complex neighbourhood of $[-X_0;X_0]$ in $X$. On a smaller neighbourhood, Cauchy's estimate bounds its $X$-derivative by $O_{X_0}(s)$ as well. Since $\partial_X(X/Y) = Y^{-3}$, the resolvent identities~\eqref{eq:stationary} give
\[ \|\Psi_E\|^2 = -\frac{1}{\mu}\,\partial_X\mathcal{G}_{H_s}(E_s + \mu X) = \frac{Y^{-3} + O_{X_0}(s)}{\mathsf{v}_*\mu}. \]
The two decaying tails extend over $1/\gamma = \mathsf{v}_*/(\mu Y)$ sites, and their squared amplitudes acquire a further factor $1/|\mathcal{W}|^2$ from the source normalisation, proportional to $Y^{-2}$ to leading order. At the maximum $E_s^*$ (again with $X_0 = 1/2$), we have $X = O(s)$ and $Y = 1 + O(s^2)$, proving the last assertion.
\end{proof}

Thus Subsection~\ref{ssec:app-weak} distinguishes three energies in the weak gap: the centring energy $E_s$ of~\eqref{eq:centre}, the arithmetic midpoint $(E_N^-(s) + E_N^+(s))/2 = E_s + O(\mu s^2)$ of the two gap edges~\eqref{eq:weakedges}, and the vacancy energy $E_s^* = E_s + O(s\mu)$ of Corollary~\ref{cor:weakvac}.

\subsection{Strict growth of the gap height}\label{ssec:app-strict}

The weighted lattice equation~\eqref{eq:weighted} also compares two energies in a gap at every flux. If $E^*$ is an interior stationary point of $\mathcal{U}_s$ in a bounded open gap (so $\Psi_{E^*}(0) = 0$) and $E$ lies in that gap, pair the weighted lattice equation~\eqref{eq:weighted} at $E$ with $\Psi_{E^*}$. Since $\Psi_{E^*}(0) = 0$ and $K$ is self-adjoint, substituting the equation at $E^*$ gives
\[ \mathcal{K}(E^*)\mathcal{G}_{H_s}(E) = (E - E^*)\langle Q\Psi_E ; \Psi_{E^*} \rangle. \]
Because the axis balance used in the weighted lattice equation~\eqref{eq:weighted} holds at every flux (the vacancy proposition, Proposition~\ref{prop:vacancy}), this comparison holds at rational flux as well.

\begin{corollary}[Strict growth of the gap height]\label{cor:strict}
At irrational flux $\alpha$ on the restoring path~\eqref{eq:path} with $C > 0$, the logarithmic derivative in the quadrant-mass formula~\eqref{eq:quadrant} lies strictly between $0$ and $2$ in every bounded open gap at $0 < s \le 1$ (taken from the left at $s = 1$).
\end{corollary}

\begin{proof}
We show that the vacancy mode $\Psi_{E_s^*}$ carries positive weight on the open vertical axis, where both $Q$ and $1 - Q$ equal $1/2$. In the coordinates $(j, \ell) = (n, n + m)$ of Section~\ref{sec:first}, the line $j = 0$ is the vertical axis $n = 0$ (with $\ell = m$), and the site gauge factor $e^{-iwj\ell}$ passing from the symmetric gauge to the $(j, \ell)$ Landau gauge equals $1$ there. Fourier transformation in $\ell = n + m$ therefore identifies $\Psi_{E_s^*}(0, \ell)$ with the Fourier coefficients of the continuous function $\varphi \mapsto \mathcal{G}_{J_\varphi}(E_s^*)$. Its mean over $\varphi$ is $\mathcal{G}_{H_s}(E_s^*) = 0$, whereas its value at $\varphi = 0$ is $\mathcal{G}_{J_0}(E_s^*) \ne 0$ by the symmetry-centre lemma (Lemma~\ref{lem:mirror}). Thus at least one vertical-axis site $(0, \ell)$ with $\ell \ne 0$ has nonzero weight in $\Psi_{E_s^*}$. Both $Q$ and $1 - Q$ count half of that weight in the quadrant-mass formula~\eqref{eq:quadrant}, yielding both strict inequalities.
\end{proof}

\subsection{Large-square limit, edge continuity, and the rational-flux potential}\label{ssec:app-rational}

The site spectral probability $\nu_H$ of the magnetic Hamiltonian~\eqref{eq:model} is also the weak limit of the normalised eigenvalue counting measures of $H$ restricted to large finite squares of $\Z^2$ (with boundary bonds removed). Indeed, for every fixed integer power $H^{j_0}$ ($j_0 \ge 0$), only closed walks starting within $j_0$ lattice steps of the boundary can meet a removed bond, and those boundary sites occupy a vanishing fraction of the square as its side length grows. Hence the normalised traces converge to $\tau(H^{j_0})$ for every $j_0 \ge 0$, and polynomial approximation extends weak convergence to every continuous energy test function.

At fixed flux, every gap edge $E_N^-, E_N^+$ ($0 < N < 1$) is Lipschitz in the Hamiltonian, even when a gap closes. Putting $\mathsf{d} = \|H' - H\|$, we have $H - \mathsf{d}I \le H' \le H + \mathsf{d}I$. For every bounded positive operator $\mathcal{B} \ge 0$ in the magnetic algebra and every smooth decreasing cutoff function $\Phi$, the trace derivative used in the vacancy proposition (Proposition~\ref{prop:vacancy}) gives
\[ \partial_{\mathsf{t}}\,\tau\bigl(\Phi(H + \mathsf{t}\mathcal{B})\bigr) = \tau\bigl(\mathcal{B}^{1/2}\Phi'(H + \mathsf{t}\mathcal{B})\mathcal{B}^{1/2}\bigr) \le 0. \]
Approximating the indicator of $]{-\infty};E]$ from above by smooth decreasing functions $\Phi$ gives $F_H(E - \mathsf{d}) \le F_{H'}(E) \le F_H(E + \mathsf{d})$. Taking the two gap-edge infima in Section~\ref{sec:intro} bounds the change of each gap edge at every $0 < N < 1$ by $\mathsf{d}$. In terms of the four hopping strengths of the magnetic Hamiltonian~\eqref{eq:model}, $\mathsf{d} \le 2\sum_g |t'_g - t_g|$.

\begin{proposition}[Potential on the spectrum at rational flux]\label{prop:rational}
At a reduced rational flux $p/q$ ($0 \le p < q$, $\gcd(p, q) = 1$) and every point $0 \le s \le 1$ of the restoring path~\eqref{eq:path} with $C > 0$, the logarithmic potential on the spectrum satisfies
\begin{equation}\label{eq:rational}
0 \le \mathcal{U}_{p/q,s}(E) - \log(C) \le \frac{\log(24)}{q}\qquad (E \in \sigma(H_s)).
\end{equation}
\end{proposition}

\begin{proof}
We bound Chambers' determinant on the unit torus of wraps from above using the root-modulus bound~\eqref{eq:rootbound} and from below in logarithmic mean using Jensen's inequality in each wrap.

\textbf{Step 1: Winding structure of Chambers' determinant.} Recall from the rational-flux discussion of Section~\ref{sec:floor} that at reduced flux $p/q$ (with $\omega = e^{2\pi ip/q}$), the eigenvalues $X_U, X_V$ of $U^q, V^q$ are the wraps of the $q \times q$ magnetic block $H_{\text{\upshape block}}$. Its Chambers determinant takes the form
\[ \mathcal{D}_E(X_U, X_V) = \det(EI - H_{\text{\upshape block}}) = P_{q,s}(E) + \Sigma_q(X_U, X_V). \]
Twisting the generators by $U \mapsto e^{i\vartheta_U}U$ and $V \mapsto e^{i\vartheta_V}V$ multiplies $X_U, X_V$ by $e^{iq\vartheta_U}, e^{iq\vartheta_V}$; conjugating $H_{\text{\upshape block}}$ by $U$ or $V$ rotates the other phase by $\omega^{\pm 1}$ without changing the determinant, so every surviving monomial has both net displacements divisible by $q$. Because each of the $q$ factors in the determinant changes each coordinate by at most $1$, every nonzero winding takes the same extremal displacement in that coordinate in all $q$ factors and cannot use an energy entry $E$ (also for $q = 1, 2$, by multilinearity when hops share a matrix entry); hence both winding indices lie in $\{-1, 0, 1\}$ and every winding coefficient is independent of $E$~\cite[proof of Theorem~3.3]{CEY}~\cite[(3.3)--(3.6)]{HTHK}.

\textbf{Step 2: Upper bound via the bond factorisation.} For the restoring path $H_s = (sx, sy, C, s^2 D)$, the four corner windings each traverse one diagonal bond $q$ times, so their coefficients have modulus at most $C^q$, with equality at the southeast corner ($X_U X_V^{-1}$) and its conjugate. For each of the four axial windings, take the roots $u, v$ in the root-modulus bound~\eqref{eq:rootbound} for that axis. Writing $\zeta_j = \zeta_0\omega^j$ with $\zeta_0 = e^{i(\varphi + \pi p/q)}$ (so $\zeta_0^q = (-1)^p X_V$) and applying $\prod_{j=0}^{q-1} (1 + z\omega^j) = 1 - (-z)^q$ to the factored eastward right bond gives
\begin{align*}
\prod_{j=0}^{q-1} \bigl(C\zeta_j^{-1} + sx + s^2 D\zeta_j\bigr)
&= \prod_{j=0}^{q-1} C\zeta_j^{-1}(1 + su\zeta_j/C)(1 + sv\zeta_j/C) \\
&= (-1)^{p(q-1)} C^q \zeta_0^{-q}\bigl(1 - (-su\zeta_0/C)^q\bigr)\bigl(1 - (-sv\zeta_0/C)^q\bigr).
\end{align*}
Only the two single $q$-th powers contribute to that axial coefficient, so its modulus is at most $|su|^q + |sv|^q \le 2C^q$ (and identically for the remaining axial windings, with $y$ in place of $x$ on the north--south axis). Thus $|\Sigma_q(X_U, X_V)| \le (4 + 8)C^q$ on $|X_U| = |X_V| = 1$. At a band energy $E \in \sigma(H_s)$, some unit-modulus wraps make $\mathcal{D}_E = 0$, so $|P_{q,s}(E)| \le 12C^q$ and hence $|\mathcal{D}_E(X_U, X_V)| \le 2(4 + 8)C^q = 24C^q$ at all unit-modulus wraps. By the block trace, the wrap mean of $\log(|\mathcal{D}_E|)$ equals $q\mathcal{U}_{p/q,s}(E)$, also at real $E$ by letting the imaginary part decrease to $0$, as in the axial formula~\cite[(4), (7)]{Krasovsky}; this gives the upper bound in the finite-period bound~\eqref{eq:rational}.

\textbf{Step 3: Lower bound by Jensen's inequality.} Since both winding indices lie in $\{-1, 0, 1\}$, the southeast winding coefficient (of modulus $C^q$) is the constant term of the polynomial
\[ \widetilde{\mathcal{D}}_E(X_U, X_V) = X_U X_V\,\mathcal{D}_E(X_U^{-1}, X_V),\qquad |\widetilde{\mathcal{D}}_E(0, 0)| = C^q. \]
It has the same logarithmic mean on the unit torus $|X_U| = |X_V| = 1$. Applying Jensen's inequality in $X_U$ and then in $X_V$ bounds this mean below by $\log(|\widetilde{\mathcal{D}}_E(0, 0)|) = q\log(C)$, proving the finite-period bound~\eqref{eq:rational}.
\end{proof}

\end{document}